\documentclass[opre,nonblindrev]{informs3}
\RequirePackage{fix-cm}
\OneAndAHalfSpacedXI

\usepackage[english]{babel}
\usepackage[T1]{fontenc}
\usepackage{amsfonts,amssymb}
\usepackage[sc]{mathpazo}
\usepackage[protrusion=false,expansion=true]{microtype}
\usepackage{mathtools}
\allowdisplaybreaks[0]
\usepackage{booktabs,multirow,placeins,enumitem}
\usepackage[dvipsnames]{xcolor}
\usepackage[caption=false,labelformat=simple]{subfig}
\usepackage[export]{adjustbox}
\usepackage{tikz}
\usetikzlibrary{arrows.meta,calc}
\usepackage{pgfplots}
\pgfplotsset{compat=1.16}
\usepgfplotslibrary{fillbetween}

\usepackage{natbib}
\bibpunct[, ]{(}{)}{,}{a}{}{,}
\def\bibfont{\small}

\usepackage{hyperref}
\hypersetup{
  colorlinks=true, linkcolor=purple, citecolor=purple, urlcolor=cyan,
  hypertexnames=false, pdfpagemode=UseOutlines,
  pdftitle={Integral-Valid Cuts for Benders Decomposition via Hamming Disjunctions},
  pdfauthor={Kaiwen Fang, Geunyeong Byeon, Hanbin Yang}
}

\tikzset{
fig axis/.style={draw=figedge,line width=0.6pt,-{Latex[length=1.8mm,width=1.3mm]}},
fig rotation/.style={draw=red!70!black,line width=1.2pt,line cap=round,-{Latex[length=2.1mm,width=1.5mm]}},
fig marker/.style={draw=figedge,line width=0.8pt,{Latex[length=1.5mm,width=1.1mm]}-{Latex[length=1.5mm,width=1.1mm]}},
fig pivot/.pic={\fill[figedge] (0,0) circle (1.9pt);\draw[figedge,line width=0.7pt] (0,0) circle (3.6pt);}
}

\graphicspath{{figures/}}

\newcommand\norm[1]{\left\lVert#1\right\rVert}

\renewcommand{\vec}[1]{%
  \boldsymbol{#1}
}

\newcommand{\xx}{\vec{x}}
\newcommand{\yy}{\vec{y}}
\newcommand{\uu}{\vec{u}}
\newcommand{\zz}{\vec{z}}
\newcommand{\ww}{\vec{w}}

\newcommand{\cc}{\vec{c}}
\newcommand{\ff}{\vec{f}}
\newcommand{\bb}{\vec{b}}
\newcommand{\dd}{\vec{d}}

\newcommand{\vzero}{\boldsymbol{{0}}}

\newcommand{\cut}{\mathcal{H}}

\newcommand{\epi}{\mathcal{E}}

\newcommand{\calC}{\mathcal{C}}
\newcommand{\calO}{\mathcal{O}}

\DeclareMathOperator*{\dom}{dom}

\DeclareMathOperator{\conv}{conv}
\DeclareMathOperator{\proj}{proj}

\TheoremsNumberedThrough
\ECRepeatTheorems
\EquationsNumberedThrough

\begin{document}
\DeclareFontShape{T1}{pplx}{b}{sc}{<->ssub*pplx/b/n}{}
\RUNAUTHOR{Fang, Byeon, and Yang}
\RUNTITLE{Integral-Valid Benders Cuts}
\renewcommand{\TITLEfont}{\fontsize{18}{22}\selectfont}
\TITLE{Integral-Valid Cuts for Benders Decomposition\\via Hamming Disjunctions}
\ARTICLEAUTHORS{
\AUTHOR{Kaiwen Fang\textsuperscript{a}, Geunyeong Byeon\textsuperscript{a}, Hanbin Yang\textsuperscript{b,*}}
\AFF{\textsuperscript{a}School of Computing and Augmented Intelligence, Arizona State University\\
\textsuperscript{b}School of Business and Management, The Hong Kong University of Science and Technology\\[2pt]
\textsuperscript{*}\,Corresponding author: \href{mailto:hanbinyang1228@gmail.com}{\textcolor{black}{hanbinyang1228@gmail.com}}}
}

\ABSTRACT{
Benders decomposition is widely used to solve large-scale mixed-integer programming problems, and its efficiency can be influenced by the strength of the generated cuts. We consider problems in which all master decision variables are binary. Ordinary Benders cuts are valid throughout a continuous relaxation of the master feasible set. However, validity is required only at feasible \emph{integer} points, and we show that the redundant validity at fractional points can restrict cut slopes and weaken the lower bounds at other binary points. To mitigate this issue, we impose a \emph{Hamming disjunction} on the continuous copies of the binary master variables in the subproblem, restricting the copies either to the feasible binary points in a neighborhood of the current master solution or to a continuous residual region. Relaxing the validity requirement at the fractional points excluded by this disjunction can enlarge the set of admissible cut slopes, allowing Benders cuts that are tight at the current master solution to provide stronger bounds elsewhere. We derive a cut-generation linear program that directly selects the coefficients of a Benders cut valid on the Hamming disjunction. Computational experiments confirm the effectiveness of the proposed framework, demonstrating superior overall computational performance compared with existing cut-generation methods on the large-scale problems.\looseness=-1\relax
}


\MANUSCRIPTNO{}
\renewcommand{\theARTICLETOP}{}
\RRHFirstLine{}
\LRHFirstLine{}
\RRHSecondLine{\itshape\theRUNTITLE}
\LRHSecondLine{\itshape\theRUNTITLE}
\ECRRHSecondLine{\itshape\theRUNTITLE}
\ECLRHSecondLine{\itshape\theRUNTITLE}

\maketitle

\section{Introduction}\label{sec:introduction}

Mixed-integer programming (MIP) is widely used to model facility location~\citep{fischetti2017redesigning}, production routing under demand uncertainty~\citep{adulyasak2015benders}, and stochastic network design~\citep{bertsimas2025stochastic}. Applications also include prepositioning strategic reserves for disaster preparedness~\citep{zbib2024mutual}, flow hub location in e-commerce~\citep{wu2026machine}, and learning optimal classification trees~\citep{aghaei2025strong}. Benders decomposition~\citep{benders1962partitioning} is a common approach for solving large-scale MIP models in these applications. It separates the original problem into a master problem and one or more subproblems, and uses Benders cuts to represent the subproblem values in the master problem. The strength of these cuts affects the quality of the lower bounds and the computational efficiency of the algorithm.

In this work, we consider a mixed-integer linear program with binary master decision variables $\xx$ and continuous subproblem variables $\yy$. Let $P\coloneqq\{\xx\in\mathbb{R}^n\mid D\xx\ge\dd\}$ be a bounded polyhedron contained in $[0,1]^n$, and let $X\coloneqq P\cap\{0,1\}^n\ne\varnothing$. The original problem is
\begin{align}
\min_{\xx\in X,\;\yy\ge\vzero}\quad&\cc^{\top}\xx+\ff^{\top}\yy\tag{$\mbox{OP}$}\label{opt:generic-milp}\\
\text{s.t.}\qquad&T\xx+W\yy\ge\bb, \notag
\end{align}
where $\cc\in\mathbb{R}^n$, $\ff\in\mathbb{R}^{n'}$, $\bb\in\mathbb{R}^m$, and $T$ and $W$ have compatible dimensions. Fixing $\xx$ gives a linear programming (LP) subproblem, whose optimal value defines the subproblem value function
\begin{equation}
Q(\xx)\coloneqq\min\left\{\ff^{\top}\yy\;\middle|\;W\yy\ge\bb-T\xx,\;\yy\ge\vzero\right\}.
\tag{$\mbox{PSP}$}\label{generic-milp-projection-psp}
\end{equation}
We define $Q$ on $\mathbb{R}^n$, with $Q(\xx)=+\infty$ whenever the subproblem at $\xx$ is infeasible.
\begin{assumption}[Subproblem feasibility and boundedness]\label{assumption:binary-complete-recourse}
For every $\xx\in P$, problem~\eqref{generic-milp-projection-psp} is feasible with a finite optimal value.
\end{assumption}
Under this assumption, problem~\eqref{opt:generic-milp} is equivalent to $\min_{\xx\in X}\{\cc^{\top}\xx+Q(\xx)\}$. Benders decomposition introduces a variable $\eta$ to represent the subproblem value and solves a master problem with objective $\cc^{\top}\xx+\eta$, iteratively adding optimality cuts $\eta\ge\ell(\xx)$ that approximate $Q$ from below.

Research on Benders decomposition has developed methods for improving cut generation and its implementation~\citep{rahmaniani2017benders}. At a current binary master solution $\bar{\xx}\in X$, an optimal dual solution of~\eqref{generic-milp-projection-psp} gives an \emph{ordinary Benders cut} $\eta\ge\ell^0(\xx)$ defined in~\eqref{eq:binary-hamming-ordinary-cut} that is \emph{tight}, meaning $\ell^0(\bar{\xx})=Q(\bar{\xx})$. However, an alternative optimal dual solution (if it exists) can give a different bound elsewhere. \citet{magnanti1981accelerating} use a core point to select a Pareto-optimal cut among these alternatives.
\citet{sherali2013generating} interpret nondominated cut generation as a multiobjective optimization problem and use small perturbations of the subproblem right-hand side to generate maximal nondominated cuts. Other approaches use different criteria to guide cut generation. \citet{fischetti2010note} reformulate the subproblem as a feasibility system that includes an objective bound and develop a cut-selection rule based on minimal infeasible subsystems. \citet{saharidis2010improving} use maximum feasible subsystems to generate additional cuts that bound the master objective when iterations produce mainly feasibility cuts. \citet{hosseini2024deepest} select cuts by maximizing the geometric distance in the $(\xx,\eta)$ space from the current master solution to the cut hyperplane. \citet{glomb2026pareto} introduce a notion of Pareto optimality based on the sets of master solutions that a cut excludes from optimality.

Despite these advances in cut selection, the above methods select among Benders cuts valid over the continuous region $P$ which includes fractional points in $P\setminus X$. For problem~\eqref{opt:generic-milp}, however, a Benders cut need only be \emph{integral-valid}, that is, valid at every feasible binary point in $X$ (see Definition~\ref{def:integral-valid}).  Requiring validity at fractional points can exclude cuts that are valid on $X$ but provide stronger lower bounds at other feasible binary points (see Section~\ref{sec:binary-integral-valid-reformulation}). This observation motivates us to exploit the integrality of the master variables to strengthen Benders cuts while preserving tightness at the current master solution.

Several studies exploit the integrality of the master variables to strengthen Benders cuts. \citet{angulo2016improving} improve integer L-shaped cuts by utilizing subproblem values at previously evaluated master solutions and the lower-bound information at the remaining region. However, the evaluated solutions depend on the search history, and the excluded fractional points may do little to strengthen the Benders cut in the early stages. \citet{bodur2016mixed} apply mixed-integer rounding to pairs of Benders cuts. \citet{bodur2016strengthened} compare two approaches to strengthening the Benders master problem with split cuts, one that adds split cuts to the subproblem formulation before generating Benders cuts (cut-and-project) and one that derives split cuts directly in the space of the master problem (project-and-cut). \citet{fang2025disjunctive}  develop an oracle-based project-and-cut procedure to generate disjunctive inequalities \mbox{for the Benders reformulation.}

Our objective is to strengthen the lower bounds that a Benders cut provides at other feasible binary solutions. To this end, we exploit master integrality in the subproblem by constructing Hamming disjunctions to generate stronger Benders cuts. The main contributions are as follows.
\begin{enumerate}[label=(\roman*),leftmargin=*]
\item We use subdifferentials of value functions to characterize how continuous and integral validity restrict the slopes of affine cuts that are tight at a given master solution. The resulting inclusion hierarchy explains how relaxing the validity requirement at fractional points can \emph{enlarge} the set of admissible slopes and yield stronger lower bounds at other feasible binary solutions. This improvement is possible even when the ordinary Benders cut is unique, in which case selecting among alternative optimal dual solutions \mbox{offers no improvement.}

\item We construct a \emph{Hamming disjunction} that excludes fractional points near the current binary master solution while preserving all feasible binary solutions. Using the validity conditions on its two disjuncts, we derive a cut-generation linear program that selects the Benders cut coefficients to (i) maximize the cut value at a reference point, (ii) keep the cut tight at the current solution while requiring validity only on the two disjuncts, and (iii) ensure that the cut dominates a given ordinary Benders cut throughout the binary box. By incorporating subproblem values at feasible binary solutions in successively larger Hamming neighborhoods, we obtain a nested sequence of cut families.

\item We extend the proposed methods to mixed-integer subproblems, where Benders cuts are generated from LP relaxations strengthened by adding valid inequalities. We show that even when a strengthened LP relaxation recovers the exact subproblem value at the master solution, validity at fractional master points can still exclude cut slopes that can offer stronger lower bounds at other binary solutions. The Hamming disjunction complements subproblem strengthening by relaxing the fractional validity requirements.

\item  Our computational experiments show that combining the Hamming disjunction with reference-point selection and dominance can improve lower bounds early in the solution process and accelerate convergence on larger stochastic server location and multistage generation expansion instances. Evaluating additional Hamming neighbors can reduce the number of iterations, but the cost of additional subproblem evaluations \mbox{may outweigh the savings.}

\end{enumerate}

The remainder of this paper is organized as follows. Section~\ref{sec:benders-value-function} analyzes how integral validity affects the set of admissible Benders cut slopes, introduces the Hamming disjunction, and characterizes the resulting cut family. Section~\ref{sec:binary-integral-valid-cut-generation} develops an LP formulation for cut selection. Section~\ref{sec:binary-hamming-neighborhoods} incorporates subproblem values at neighboring binary master solutions to enlarge the family of admissible cuts. Section~\ref{sec:mixed-integer-recourse} applies the method to strengthened LP relaxations of mixed-integer subproblems. Section~\ref{sec:computational-experiments} presents the computational experiments, and Section~\ref{sec:conclusions} concludes the paper. Appendices~\ref{app:computational-details}--\ref{app:reference-point-comparison} provide experimental supplementary materials and numerical results.

\section{Validity Domains and Benders Cut Slopes}\label{sec:benders-value-function}
In this section, we examine how the validity domain affects the strength of Benders cuts. We first review ordinary Benders cuts and then compare the cut slopes allowed by validity throughout $P$ with those allowed by validity only on $X$. Finally, we introduce the Hamming disjunction, which excludes fractional points that limit cut strength without enumerating $X$.

\subsection{Ordinary Benders Cuts}
Ordinary Benders cuts are constructed from dual solutions of the LP subproblem. For a given $\xx$, we introduce a copy variable $\zz$ and write the extended subproblem as
\begin{align}
\min_{\zz\in\mathbb{R}^n,\;\yy\ge\vzero}\quad
&\ff^{\top}\yy\notag\\
\text{s.t.}\qquad
&T\zz+W\yy\ge\bb && [: \uu]\tag{$\mbox{ESP}$}\label{opt:generic-milp-projection-esp}\\
&\zz=\xx && [: \vec\mu],\notag
\end{align}
where $\uu$ and $\vec\mu$ are the dual multipliers associated with the two sets of constraints, respectively. The corresponding dual problem is
\begin{align}
\max_{\uu\ge\vzero,\;\vec\mu\in\mathbb{R}^n}\left\{\uu^{\top}\bb+\vec\mu^{\top}\xx \;\middle|\; W^{\top}\uu\le\ff,\; T^{\top}\uu+\vec\mu=\vzero\right\}. \tag{$\mbox{DSP}$}\label{opt:generic-milp-projection-dsp}
\end{align}
For a binary master solution $\bar{\xx}\in X$, under Assumption~\ref{assumption:binary-complete-recourse}, the LP subproblem at $\bar{\xx}$ has a finite optimal value, and strong duality holds. Let $(\bar{\uu},\vec\mu^0)$ be an optimal solution to~\eqref{opt:generic-milp-projection-dsp} at $\bar{\xx}$. The corresponding ordinary Benders cut is $\eta\ge\ell^0(\xx)$, where
\begin{equation}
\ell^0(\xx)\coloneqq Q(\bar{\xx})+(\vec\mu^0)^{\top}(\xx-\bar{\xx})=\bar{\uu}^{\top}(\bb-T\xx),
\qquad \vec\mu^0=-T^{\top}\bar{\uu}.
\label{eq:binary-hamming-ordinary-cut}
\end{equation}
Weak duality ensures that the Benders cut $\ell^0$ is a lower approximation of the value function $Q$, while strong duality gives $\ell^0(\bar{\xx})=Q(\bar{\xx})$. Thus, the cut is valid throughout $P$ and tight at $\bar{\xx}$. By the definition of a subgradient, we have $\vec\mu^0\in\partial Q(\bar{\xx})$. Conversely, by strong LP duality, for every $\vec\mu\in\partial Q(\bar{\xx})$, there exists $\uu$ such that $(\uu,\vec\mu)$ is an optimal solution to~\eqref{opt:generic-milp-projection-dsp} at $\bar{\xx}$. Thus, $\partial Q(\bar{\xx})$ is the set of slopes of ordinary Benders cuts tight at $\bar{\xx}$. To make the slope explicit in the notation, we write $\ell_{\vec\mu}(\xx)\coloneqq Q(\bar{\xx})+\vec\mu^{\top}(\xx-\bar{\xx})$ for $\vec\mu\in\mathbb{R}^n$. In the following sections, we study how to choose $\vec\mu$ so that the resulting cut is \emph{valid}, provides \emph{stronger} lower bounds than $\ell^0$ at other master decisions, and remains \emph{tight} at $\bar{\xx}$.

\subsection{Integral Validity and Cut Strength}\label{sec:binary-integral-valid-reformulation}

Since the decision variable $\xx$ is restricted to $X$, validity on $X$ suffices to provide a valid lower bound on the optimal value of problem~\eqref{opt:generic-milp}. Definition~\ref{def:integral-valid} formalizes this requirement.
\begin{definition}[Integral validity]\label{def:integral-valid}
A cut $\eta\ge\ell_{\vec\mu}(\xx)$ is \emph{integral-valid} if $\ell_{\vec\mu}(\vec{s})\le Q(\vec{s})$ holds at every feasible binary point $\vec{s}\in X$, but not necessarily at fractional points in $P\setminus X$.
\end{definition}

Let $\epi_P\coloneqq\{(\zz,\eta)\in P\times\mathbb{R}\mid\eta\ge Q(\zz)\}$ denote the epigraph of $Q$ on $P$. For each feasible binary point $\vec{s}\in X$, the corresponding \emph{fiber} is the vertical ray $\epi_P(\vec{s})\coloneqq\{\vec{s}\}\times[Q(\vec{s}),+\infty)$. For a cut $\eta\ge\ell_{\vec\mu}(\zz)$, validity throughout $P$ requires the inequality to hold on $\epi_P$, whereas integral validity requires it to hold on every fiber over $X$. Since affine inequalities are preserved under convex combinations, integral validity is equivalent to validity on the \emph{binary epigraph hull}
\begin{equation}
\cut_X\coloneqq\conv\left(\bigcup_{\vec{s}\in X}\epi_P(\vec{s})\right).
\label{eq:binary-fiber-hull}
\end{equation}

Let $\delta_S$ denote the indicator function of a set $S$, equal to zero on $S$ and $+\infty$ elsewhere. For $S\in\{P,X\}$, define $Q_S\coloneqq(Q+\delta_S)^{**}$, where the biconjugate gives the closed convex envelope of a function. Thus, the epigraph of $Q_S$ is the closed convex hull of the epigraph of $Q$ restricted to $S$. The functions $Q_P$ and $Q_X$ take the value $+\infty$ outside $P$ and $\conv(X)$, respectively.

For $S = P$, since $Q+\delta_P$ is already closed and convex, we have that $Q_P=Q+\delta_P$. Convexity of $Q$ gives $Q_P(\xx)=Q(\xx)\le Q_X(\xx)$ on $\conv(X)$. For $S = X$, the epigraph of $Q+\delta_X$ is the union of the binary fibers, and $Q_X$ is the lower boundary of $\cut_X$. The value of $Q_X$ at a point $\xx\in\conv(X)$ is obtained by expressing $\xx$ as a convex combination of binary solutions and minimizing the corresponding weighted subproblem values:
\begin{align}\label{eq:binary-restricted-value}
Q_X(\xx)=\min\left\{\sum_{\vec{s}\in X}\alpha_{\vec{s}}Q(\vec{s})\;\middle|\;\sum_{\vec{s}\in X}\alpha_{\vec{s}}\vec{s}=\xx,\;\sum_{\vec{s}\in X}\alpha_{\vec{s}}=1,\;\alpha_{\vec{s}}\ge0\quad \forall\vec{s}\in X\right\}.
\end{align}
Because every point of $X$ is an extreme point of $\conv(X)$, we have that $Q_X(\vec{s})=Q(\vec{s})$ for all $\vec{s}\in X$.

For $S\in\{P,X\}$, consider the cut $\eta\ge\ell_{\vec\mu}(\zz)=Q(\bar{\xx})+\vec\mu^{\top}(\zz-\bar{\xx})$ that guarantees tightness at $\bar{\xx}$. Validity on $S$ requires $\ell_{\vec\mu}(\zz)\le Q(\zz)$ for every $\zz\in S$. Because the cut is affine and the epigraph of $Q_S$ is the closed convex hull of the epigraph of $Q$ restricted to $S$, this requirement is equivalent to $\ell_{\vec\mu}(\zz)\le Q_S(\zz)$ for every $\zz\in\conv(S)$. Using $Q_S(\bar{\xx})=Q(\bar{\xx})$, the latter inequality becomes $Q_S(\zz)\ge Q_S(\bar{\xx})+\vec\mu^{\top}(\zz-\bar{\xx})$, which is the subgradient condition at $\bar{\xx}$. Thus, the slopes of cuts that are tight at $\bar{\xx}$ and valid on $S$ are the subgradients of $Q_S$ at $\bar{\xx}$:
\begin{align}
\vec\mu\in\partial Q_S(\bar{\xx})
&\quad\Longleftrightarrow\quad
\ell_{\vec\mu}(\zz)\le Q(\zz) && \forall\zz\in S.
\label{eq:restricted-tight-slope}
\end{align}
To compare their strength, we maximize the cut value at a reference point $\hat{\xx}\in\conv(X)$. Proposition~\ref{prop:binary-tight-slope-hierarchy} compares the available slopes and the best lower bounds they provide.

\begin{proposition}[Hierarchy of tight slopes]\label{prop:binary-tight-slope-hierarchy}
For every $\bar{\xx}\in X$,
\begin{equation}
\partial Q(\bar{\xx})\subseteq\partial Q_P(\bar{\xx})\subseteq\partial Q_X(\bar{\xx}).
\label{eq:binary-tight-slope-hierarchy}
\end{equation}
For every reference point $\hat{\xx}\in\conv(X)$, all maxima below are attained and
\begin{align}
\max_{\vec\mu\in\partial Q_X(\bar{\xx})}\ell_{\vec\mu}(\hat{\xx})
&\ge\max_{\vec\mu\in\partial Q_P(\bar{\xx})}\ell_{\vec\mu}(\hat{\xx})=\max_{\vec\mu\in\partial Q(\bar{\xx})}\ell_{\vec\mu}(\hat{\xx}).
\label{eq:binary-best-tight-cut-comparison}
\end{align}
The first inequality can be strict.
\end{proposition}
\proof{Proof.}
By construction, $Q\le Q_P\le Q_X$ and $Q(\bar{\xx})=Q_P(\bar{\xx})=Q_X(\bar{\xx})$. For any $\vec\mu\in\partial Q(\bar{\xx})$, the subgradient inequality gives $Q_P(\zz)\ge Q(\zz)\ge Q(\bar{\xx})+\vec\mu^{\top}(\zz-\bar{\xx})=Q_P(\bar{\xx})+\vec\mu^{\top}(\zz-\bar{\xx})$ for $\zz\in\mathbb{R}^n$. Thus, $\vec\mu\in\partial Q_P(\bar{\xx})$. Similarly, for any $\vec\mu\in\partial Q_P(\bar{\xx})$, $Q_X(\zz)\ge Q_P(\zz)\ge Q_P(\bar{\xx})+\vec\mu^{\top}(\zz-\bar{\xx})=Q_X(\bar{\xx})+\vec\mu^{\top}(\zz-\bar{\xx})$ for $\zz\in\mathbb{R}^n$, which gives $\vec\mu\in\partial Q_X(\bar{\xx})$.

The sets $\partial Q(\bar{\xx})$ and $\partial Q_P(\bar{\xx})$ are polyhedra because $Q$ and $Q_P=Q+\delta_P$ are polyhedral convex functions. For $S=X$,~\eqref{eq:restricted-tight-slope} describes $\partial Q_X(\bar{\xx})$ by finitely many linear inequalities. All three sets contain the ordinary Benders slope from~\eqref{eq:binary-hamming-ordinary-cut} by~\eqref{eq:binary-tight-slope-hierarchy}. For any $\vec\mu\in\partial Q_X(\bar{\xx})$, the subgradient inequality gives $\ell_{\vec\mu}(\hat{\xx})\le Q_X(\hat{\xx})$. This upper bound is finite by~\eqref{eq:binary-restricted-value}, since $\hat{\xx}\in\conv(X)$ and $Q$ is finite on $X$. Each maximization in~\eqref{eq:binary-best-tight-cut-comparison} thus has a nonempty polyhedral feasible set and an affine objective bounded above, so its maximum is attained.

Since $Q_P=Q+\delta_P$, the subdifferential sum rule for polyhedral convex functions~\citep[Theorem~23.8]{rockafellar1970convex} gives $\partial Q_P(\bar{\xx})=\partial Q(\bar{\xx})+N_P(\bar{\xx})$, where $N_P(\bar{\xx})\coloneqq\{\vec{v}\in\mathbb{R}^n\mid\vec{v}^{\top}(\zz-\bar{\xx})\le0\quad \forall\zz\in P\}$ is the normal cone to $P$ at $\bar{\xx}$. For the equality in~\eqref{eq:binary-best-tight-cut-comparison}, write any $\vec\mu\in\partial Q_P(\bar{\xx})$ as $\vec\mu=\vec{g}+\vec{v}$ with $\vec{g}\in\partial Q(\bar{\xx})$ and $\vec{v}\in N_P(\bar{\xx})$. Since $\hat{\xx}\in P$, $\vec{v}^{\top}(\hat{\xx}-\bar{\xx})\le0$, so $\ell_{\vec\mu}(\hat{\xx})\le\ell_{\vec{g}}(\hat{\xx})$. The choice $\vec{v}=\vzero$ gives the reverse bound. For the inequality in~\eqref{eq:binary-best-tight-cut-comparison}, choose $\vec\mu^0\in\partial Q(\bar{\xx})$ attaining the maximum at $\hat{\xx}$. By~\eqref{eq:binary-tight-slope-hierarchy}, this slope also belongs to $\partial Q_X(\bar{\xx})$, so the maximum over $\partial Q_X(\bar{\xx})$ is at least $\ell_{\vec\mu^0}(\hat{\xx})$. Let $\ell^0=\ell_{\vec\mu^0}$. By~\eqref{eq:restricted-tight-slope}, $\vec\mu^0+\vec{v}\in\partial Q_X(\bar{\xx})$ if and only if $\vec{v}^{\top}(\vec{s}-\bar{\xx})\le Q(\vec{s})-\ell^0(\vec{s})$ for every $\vec{s}\in X$. The inequality in~\eqref{eq:binary-best-tight-cut-comparison} is strict if these constraints admit a slope change $\vec{v}$ with $\vec{v}^{\top}(\hat{\xx}-\bar{\xx})>0$, since
\begin{align*}
\max_{\vec\mu\in\partial Q_X(\bar{\xx})}\ell_{\vec\mu}(\hat{\xx})
&\ge \ell_{\vec\mu^0+\vec{v}}(\hat{\xx})
=\ell^0(\hat{\xx})+\vec{v}^{\top}(\hat{\xx}-\bar{\xx})>\ell^0(\hat{\xx})
=\max_{\vec\mu\in\partial Q_P(\bar{\xx})}\ell_{\vec\mu}(\hat{\xx}),
\end{align*}
where the last equality follows from the choice of $\vec\mu^0$ and the equality proved above.
\Halmos\endproof

Although restricting validity to $P$ can enlarge the slope set by adding normal directions at $\bar{\xx}$, changing the slope along these directions cannot raise the cut anywhere on $P$. In contrast, restricting validity further to $X$ allows additional slope changes because the values of $Q$ at nearby fractional points no longer constrain the cut. These changes can yield stronger bounds at other feasible binary points while preserving tightness at $\bar{\xx}$.

For $S=X$, condition~\eqref{eq:restricted-tight-slope} requires $\ell_{\vec\mu}(\vec{s})\le Q(\vec{s})$ at every feasible binary solution $\vec{s}\in X$. Enforcing these inequalities explicitly requires enumerating $X$ and evaluating $Q$ at each point, which can become computationally prohibitive as $n$ grows. To avoid this issue, Section~\ref{sec:binary-hamming-disjunctions} introduces the Hamming disjunction, which is a specialization of the local branching disjunction~\citep{fischetti2003local}, to exclude ``critical'' fractional points.

\subsection{Geometry of the Hamming Disjunction}\label{sec:binary-hamming-disjunctions}
For $\zz\in[0,1]^n$, define $h_{\bar{\xx}}(\zz)\coloneqq\sum_{j:\bar{x}_j=0}z_j+\sum_{j:\bar{x}_j=1}(1-z_j)=\vec{\rho}_{\bar{\xx}}^{\top}(\zz-\bar{\xx})$, where $\vec{\rho}_{\bar{\xx}}\coloneqq\vec{1}-2\bar{\xx}$. At a binary point $\zz$, $h_{\bar{\xx}}(\zz)$ counts the coordinates in which $\zz$ and $\bar{\xx}$ differ and is the Hamming distance. Since $h_{\bar{\xx}}(\bar{\xx})=0$ and $h_{\bar{\xx}}(\zz)\ge1$ for every other binary point, the \emph{Hamming disjunction}
\begin{equation}
h_{\bar{\xx}}(\zz)\le0
\qquad\vee\qquad
h_{\bar{\xx}}(\zz)\ge1
\label{eq:binary-hamming-disjunction}
\end{equation}
covers every feasible binary point. The first term contains only $\bar{\xx}$, while the second contains all other feasible binary points. The disjunction excludes the points in $P$ satisfying $0<h_{\bar{\xx}}(\zz)<1$, all of which are fractional.

In the epigraph space, denote the two terms by $\mathcal{H}_0(\bar{\xx})\coloneqq\{(\zz,\eta)\in\epi_P\mid h_{\bar{\xx}}(\zz)\le0\}=\epi_P(\bar{\xx})$ and $\mathcal{H}_1(\bar{\xx})\coloneqq\{(\zz,\eta)\in\epi_P\mid h_{\bar{\xx}}(\zz)\ge1\}$. The region of the copy variable in the second term is $R_{\bar{\xx}}\coloneqq\{\zz\in P\mid h_{\bar{\xx}}(\zz)\ge1\}$. The corresponding epigraph hull is
\begin{equation}
\cut_{\bar{\xx}}^{\mathrm{H}}\coloneqq\conv\left(\mathcal{H}_0(\bar{\xx})\cup\mathcal{H}_1(\bar{\xx})\right).
\label{eq:binary-hamming-hull}
\end{equation}

For a cut tight at $\bar{\xx}$, validity on $\mathcal{H}_0(\bar{\xx})$ is automatic. Thus, validity on $\cut_{\bar{\xx}}^{\mathrm{H}}$ holds if and only if $\vec\mu$ belongs to the \emph{Hamming-valid slope family} $\mathcal{M}_{\mathrm{H}}(\bar{\xx})\coloneqq\{\vec\mu\in\mathbb{R}^n\mid\ell_{\vec\mu}(\zz)\le Q(\zz)\ \forall\zz\in R_{\bar{\xx}}\}$. Since $X\subseteq\{\bar{\xx}\}\cup R_{\bar{\xx}}\subseteq P$, the corresponding epigraph hulls are nested, and the slope sets are nested in the reverse order by~\eqref{eq:restricted-tight-slope} and~\eqref{eq:binary-tight-slope-hierarchy}. Thus, we have
\begin{equation}
\cut_X\subseteq\cut_{\bar{\xx}}^{\mathrm{H}}\subseteq\epi_P\qquad\text{and}\qquad\partial Q(\bar{\xx})\subseteq\partial Q_P(\bar{\xx})\subseteq\mathcal{M}_{\mathrm{H}}(\bar{\xx})\subseteq\partial Q_X(\bar{\xx}).
\label{eq:binary-hamming-hierarchy}
\end{equation}
Removing the fractional points satisfying $0<h_{\bar{\xx}}(\zz)<1$ before convexification can raise the lower boundary of $\cut_{\bar{\xx}}^{\mathrm{H}}$ above $Q$ at some fractional points, making the inclusion $\cut_{\bar{\xx}}^{\mathrm{H}}\subseteq\epi_P$ strict. The inclusion $\cut_X\subseteq\cut_{\bar{\xx}}^{\mathrm{H}}$ can also be strict because fractional points in $R_{\bar{\xx}}$ still impose validity requirements beyond those on $X$. Lemma~\ref{lem:binary-hamming-first-layer} shows that, to characterize $\mathcal{M}_{\mathrm{H}}(\bar{\xx})$, it suffices to check validity on the \emph{first Hamming layer} $\calC_{\bar{\xx}}\coloneqq \{\zz\in P\mid h_{\bar{\xx}}(\zz)=1\}$.

\begin{lemma}[Validity on the first Hamming layer]
\label{lem:binary-hamming-first-layer}
For every $\bar{\xx}\in X$, we have $\mathcal{M}_{\mathrm{H}}(\bar{\xx})=\{\vec\mu\in\mathbb{R}^n\mid\ell_{\vec\mu}(\zz)\le Q(\zz)\ \forall\zz\in\calC_{\bar{\xx}}\}$.
\end{lemma}
\proof{Proof.}
The cut is valid on $\cut_{\bar{\xx}}^{\mathrm{H}}$ if and only if $\vec\mu\in\mathcal{M}_{\mathrm{H}}(\bar{\xx})$, so the two statements are equivalent. Since $\calC_{\bar{\xx}}\subseteq R_{\bar{\xx}}$, every $\vec\mu\in\mathcal{M}_{\mathrm{H}}(\bar{\xx})$ satisfies $\ell_{\vec\mu}\le Q$ on $\calC_{\bar{\xx}}$. Conversely, suppose $\ell_{\vec\mu}\le Q$ on $\calC_{\bar{\xx}}$. For any $\zz\in R_{\bar{\xx}}$, set $t=h_{\bar{\xx}}(\zz)\ge1$ and $\ww=(1-1/t)\bar{\xx}+\zz/t$. Then $\ww\in P$ and $h_{\bar{\xx}}(\ww)=1$, so $\ww\in\calC_{\bar{\xx}}$. Convexity of $Q$ gives $Q(\ww)\le(1-1/t)Q(\bar{\xx})+Q(\zz)/t$, while $\ell_{\vec\mu}(\ww)=(1-1/t)Q(\bar{\xx})+\ell_{\vec\mu}(\zz)/t$. Subtracting and multiplying by $t$ yields $Q(\zz)-\ell_{\vec\mu}(\zz)\ge t\bigl[Q(\ww)-\ell_{\vec\mu}(\ww)\bigr]\ge0$, so $\vec\mu\in\mathcal{M}_{\mathrm{H}}(\bar{\xx})$.
\Halmos\endproof

\begin{example}[Cut strengthening via Hamming disjunction]\label{ex:binary-hamming-cut-generation}
Consider $P=[0,1]^2$, $X=\{0,1\}^2$, and $Q(\zz)=\max\{0,2(z_1+z_2)-1\}$. Given $\bar{\xx}=(0,0)$, we have $Q(\bar{\xx})=0$ and $h_{\bar{\xx}}(\zz)=z_1+z_2$.

\paragraph{Ordinary Benders cut.} Any affine cut tight at $\bar{\xx}$ has the form $\eta\ge\widetilde\mu_1z_1+\widetilde\mu_2z_2$. Since $Q$ is zero for $z_1+z_2\le\tfrac12$, we have $\partial Q(\bar{\xx})=\{\vzero\}$. Thus, the cut $\eta\ge\ell^0(\zz)=0$ in Figure~\ref{subfig:binary-hamming-before} is the unique ordinary Benders cut. Further, we have $\partial Q_P(\bar{\xx})=\partial Q(\bar{\xx})+N_P(\bar{\xx})=(-\infty,0]^2$. However, since $\zz\ge\vzero$ on $P$, none of the additional slopes from $N_P(\bar{\xx})$ yields a stronger lower bound than $\ell^0$ at any point in $P$.

\paragraph{Hamming disjunction.} The Hamming disjunction excludes $0<z_1+z_2<1$. On the line segment $\calC_{\bar{\xx}}=\{\zz\in P\mid z_1+z_2=1\}$, $Q(\zz)=1$. By Lemma~\ref{lem:binary-hamming-first-layer}, membership in $\mathcal{M}_{\mathrm{H}}(\bar{\xx})$ reduces to the endpoints $(1,0)$ and $(0,1)$ of this segment and gives $\widetilde\mu_1,\widetilde\mu_2\le1$. Thus, $\mathcal{M}_{\mathrm{H}}(\bar{\xx})=(-\infty,1]^2$ strictly contains $\partial Q_P(\bar{\xx})$. The newly available slope $\widetilde{\vec\mu}=(1,1)$ gives $\eta\ge\widetilde\ell(\zz)=z_1+z_2$, which remains tight at $\bar{\xx}$. The lower bounds at $(1,0)$, $(0,1)$, and $(1,1)$ increase from zero to $1$, $1$, and $2$, respectively.

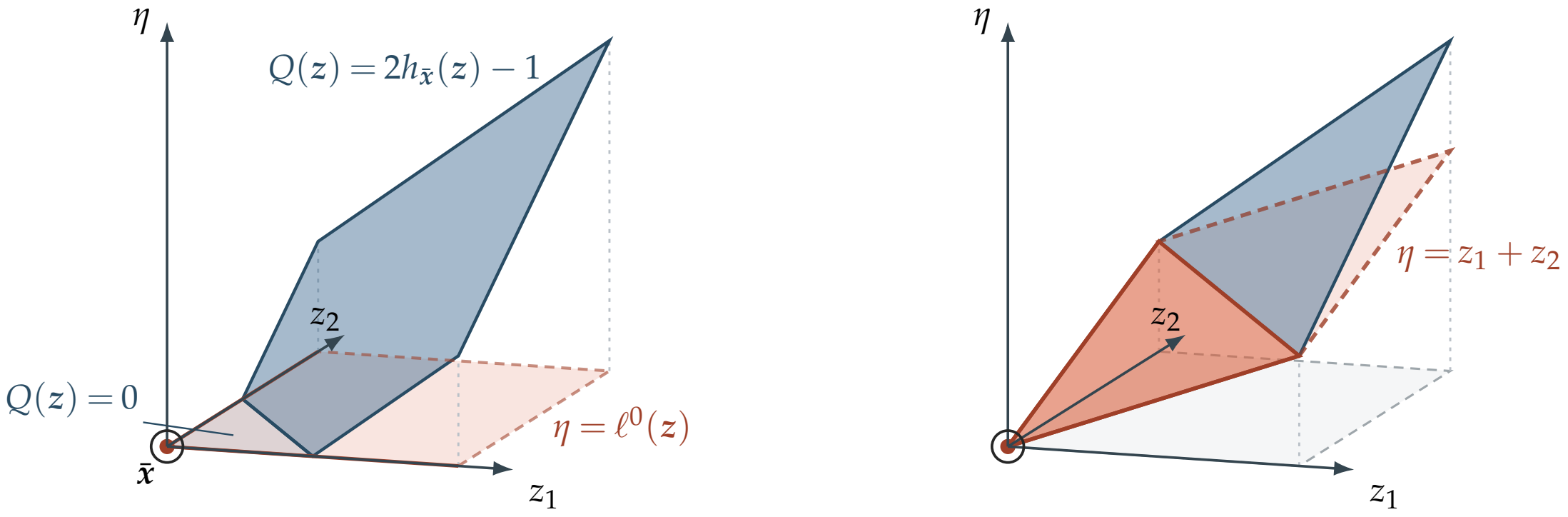
\begin{figure}[htpb]
\vspace{-.3cm}
\centering
\caption{Cuts generated at $\bar{\xx}=(0,0)$ before and after Hamming removal.}\label{fig:binary-hamming-epigraph-space}
\definecolor{epiblue}{HTML}{4D7699}
\definecolor{epibluedark}{HTML}{284B63}
\definecolor{hamorange}{HTML}{D95F3B}
\definecolor{hamorangedark}{HTML}{9F3F28}
\definecolor{ghostgray}{HTML}{A7B0B8}
\definecolor{edgegray}{HTML}{34454F}
\tikzset{
font=\footnotesize,
axisthree/.style={draw=edgegray,line width=0.68pt,-{Latex[length=1.9mm,width=1.35mm]}},
footprint/.style={draw=edgegray!48,fill=ghostgray!11,line width=0.58pt,dash pattern=on 2.6pt off 1.8pt},
projection/.style={draw=ghostgray!78,line width=0.54pt,dash pattern=on 1.0pt off 1.6pt},
qflat/.style={draw=epibluedark,fill=epiblue,draw opacity=0.88,fill opacity=0.16,line width=0.82pt},
qsloped/.style={draw=epibluedark,fill=epiblue,fill opacity=0.50,line width=0.82pt},
qedge/.style={draw=epibluedark,line width=0.82pt},
ordinaryface/.style={draw=none,fill=hamorange,fill opacity=0.16},
ordinaryedge/.style={draw=hamorangedark,line width=0.96pt},
ordinaryhidden/.style={draw=hamorangedark,draw opacity=0.58,line width=0.78pt,dash pattern=on 2.6pt off 1.8pt},
validback/.style={draw=hamorangedark,draw opacity=0.58,fill=hamorange,fill opacity=0.16,line width=1.02pt,dash pattern=on 2.8pt off 1.9pt},
validface/.style={draw=hamorangedark,fill=hamorange,fill opacity=0.58,line width=1.02pt},
validedge/.style={draw=hamorangedark,line width=1.02pt},
validhidden/.style={draw=hamorangedark,draw opacity=0.58,line width=1.02pt,dash pattern=on 2.8pt off 1.9pt}
}
\subfloat[Cut before Hamming removal]{%
\label{subfig:binary-hamming-before}%
\begin{minipage}[b]{0.48\textwidth}
\centering
\begin{tikzpicture}
\begin{scope}[
shift={(0.95cm,0.58cm)},
x={(2.70cm,-0.18cm)},
y={(1.40cm,0.88cm)},
z={(0cm,1.02cm)}
]
\filldraw[ordinaryface]
(0,0,0) -- (1,0,0) -- (1,1,0) -- (0,1,0) -- cycle;
\draw[projection] (1,0,0) -- (1,0,1);
\draw[projection] (0,1,0) -- (0,1,1);
\draw[projection] (1,1,0) -- (1,1,3);

\filldraw[qflat]
(0,0,0) -- (0.5,0,0) -- (0,0.5,0) -- cycle;
\filldraw[qsloped]
(0.5,0,0) -- (1,0,1) -- (1,1,3) -- (0,1,1) -- (0,0.5,0) -- cycle;
\draw[qedge] (0.5,0,0) -- (0,0.5,0);
\draw[ordinaryedge] (0,0,0) -- (1,0,0);
\draw[ordinaryedge] (0,0,0) -- (0,1,0);
\draw[ordinaryhidden] (1,0,0) -- (1,1,0) -- (0,1,0);

\fill[hamorangedark] (0,0,0) circle (2.0pt);
\node[anchor=north east,xshift=-2pt,yshift=-2pt,inner sep=1pt] at (0,0,-0.04) {$\bar{\xx}$};
\draw[epibluedark,line width=0.45pt] (0.15,0.15,0) -- (-0.02,-0.12,0.32) node[anchor=south east,inner sep=1pt] {$Q(\zz)=0$};
\node[text=epibluedark,anchor=center,fill opacity=0.82,text opacity=1,inner sep=1pt] at (0.40,0.8,2.8) {$Q(\zz) = 2h_{\bar{\xx}}({\zz})-1$};
\node[text=hamorangedark,anchor=west,fill opacity=0.80,text opacity=1,inner sep=1pt] at (1.1,0.4,0.03) {$\eta = \ell^0(\zz)$};

\draw[axisthree] (0,0,0) -- (1.19,0,0) node[below right] {$z_1$};
\draw[axisthree] (0,0,0) -- (0,1.18,0)
node[above left,fill opacity=0.82,text opacity=1,inner sep=0.7pt] {$z_2$};
\draw[axisthree] (0,0,0) -- (0,0,3.86) node[left] {$\eta$};
\draw[black!85,line width=0.7pt] (0,0,0) circle[radius=4.2pt];
\end{scope}
\end{tikzpicture}
\end{minipage}%
}
\hfill
\subfloat[Cut after Hamming removal]{%
\label{subfig:binary-hamming-after}%
\begin{minipage}[b]{0.48\textwidth}
\centering
\begin{tikzpicture}
\begin{scope}[
shift={(8.30cm,0.58cm)},
x={(2.70cm,-0.18cm)},
y={(1.40cm,0.88cm)},
z={(0cm,1.02cm)}
]
\filldraw[footprint]
(0,0,0) -- (1,0,0) -- (1,1,0) -- (0,1,0) -- cycle;
\draw[projection] (1,0,0) -- (1,0,1);
\draw[projection] (0,1,0) -- (0,1,1);
\draw[projection] (1,1,0) -- (1,1,3);

\filldraw[validback]
(1,0,1) -- (1,1,2) -- (0,1,1) -- cycle;
\filldraw[qsloped]
(1,0,1) -- (1,1,3) -- (0,1,1) -- cycle;
\draw[qedge] (1,0,1) -- (0,1,1);

\filldraw[validface]
(0,0,0) -- (1,0,1) -- (0,1,1) -- cycle;
\draw[validedge] (0,0,0) -- (1,0,1);
\draw[validedge] (0,0,0) -- (0,1,1);
\draw[validhidden] (1,0,1) -- (1,1,2) -- (0,1,1);

\fill[hamorangedark] (0,0,0) circle (2.0pt);
\node[text=hamorangedark,anchor=west,fill opacity=1.0,text opacity=1,inner sep=1pt]at (0.80,1.0,1.0) {$\eta = z_1+z_2$};

\draw[axisthree] (0,0,0) -- (1.19,0,0) node[below right] {$z_1$};
\draw[axisthree] (0,0,0) -- (0,1.18,0)
node[above left,fill opacity=0.82,text opacity=1,inner sep=0.7pt] {$z_2$};
\draw[axisthree] (0,0,0) -- (0,0,3.86) node[left] {$\eta$};
\draw[black!85,line width=0.7pt] (0,0,0) circle[radius=4.2pt];
\end{scope}
\end{tikzpicture}
\end{minipage}%
}
\vspace{-.5cm}
\end{figure}

Figure~\ref{fig:binary-hamming-epigraph-space} compares the strengthened cut $\widetilde{\ell}$ with the ordinary cut $\ell^0$. The strengthened cut exceeds $Q$ precisely on the excluded fractional region $0<z_1+z_2<1$, over which the blue surface is omitted in Figure~\ref{subfig:binary-hamming-after}. Since $\partial Q(\bar{\xx})=\{\vzero\}$, every method that selects among optimal dual solutions (e.g.,~\citet{magnanti1981accelerating}) yields the same cut $\ell^0$. Hence, the improvement comes entirely from restricting the validity domain.
\Halmos\end{example}

\section{Cut Selection by Linear Programming}\label{sec:binary-integral-valid-cut-generation}
The last section characterizes the slopes of cuts that are valid on $\cut_{\bar{\xx}}^{\mathrm{H}}$ and tight at $\bar{\xx}$. The additional slopes can yield stronger lower bounds, but the improvement depends on which cut is selected. In this section, we develop an LP formulation to select cut slopes from the set $\mathcal{M}_{\mathrm{H}}(\bar{\xx})$, with the aim of strengthening the approximation of $Q$ at other feasible binary master solutions.

\subsection{A Formulation for Valid Cuts}\label{sec:binary-hamming-slope-selection}

Validity on $\cut_{\bar{\xx}}^{\mathrm{H}}$ is equivalent to validity on both $\mathcal{H}_0(\bar{\xx})$ and $\mathcal{H}_1(\bar{\xx})$. For the cut $\eta\ge\widetilde v+\widetilde{\vec\mu}^{\top}\zz$, each point $(\zz,\eta)$ in either term imposes the upper bound $\widetilde v\le\eta-\widetilde{\vec\mu}^{\top}\zz$ on the intercept. For a fixed slope $\widetilde{\vec\mu}$, minimizing these upper bounds over each term gives the largest intercept allowed by that term. Thus, the cut is valid if and only if
\begin{subequations}\label{eq:binary-hamming-termwise-validity}
\begin{align}
\widetilde{v}
&\le
\min\left\{
\eta-\widetilde{\vec\mu}^{\top}{\zz}
\;\middle|\;
({\zz},\eta)\in\mathcal{H}_0(\bar{\xx})
\right\},
\label{eq:binary-hamming-first-term-validity}\\
\widetilde{v}
&\le
\min\left\{
\eta-\widetilde{\vec\mu}^{\top}{\zz}
\;\middle|\;
({\zz},\eta)\in\mathcal{H}_1(\bar{\xx})
\right\}.
\label{eq:binary-hamming-second-term-validity}
\end{align}
\end{subequations}

On the first term, $\zz=\bar{\xx}$ and $\eta\ge Q(\bar{\xx})$, so condition~\eqref{eq:binary-hamming-first-term-validity} reduces to
\begin{equation}
\widetilde v+\widetilde{\vec\mu}^{\top}\bar{\xx}
\le Q(\bar{\xx}).
\label{con:binary-hamming-anchor-validity}
\end{equation}
The cut value at $\bar{\xx}$ cannot exceed $Q(\bar{\xx})$, and equality in~\eqref{con:binary-hamming-anchor-validity} is tightness at $\bar{\xx}$. On the second term, $\zz$ ranges over $R_{\bar{\xx}}$ and the minimum over $\eta$ is attained at $Q(\zz)$. Suppose that $R_{\bar{\xx}}\ne\varnothing$; otherwise, the second term is empty and imposes no condition. Substituting the subproblem formulation~\eqref{generic-milp-projection-psp} of $Q$ shows that the minimum in~\eqref{eq:binary-hamming-second-term-validity} is the optimal value of
\begin{subequations}\label{opt:binary-hamming-second-term}
\begin{align}
\min_{\substack{{\zz}\in\mathbb{R}^n,\; {\yy}\ge\vzero}}\quad
&\ff^{\top}\yy-\widetilde{\vec\mu}^{\top}\zz
\label{obj:binary-hamming-second-term}\\
\text{s.t.}\quad\quad &T\zz+W\yy\ge\bb && [:\widetilde{\uu}]
\label{con:binary-hamming-second-recourse}\\
&D\zz\ge\dd && [:\widetilde{\vec\gamma}]
\label{con:binary-hamming-second-domain}\\
&\vec{\rho}_{\bar{\xx}}^{\top}\zz
\ge1+\vec{\rho}_{\bar{\xx}}^{\top}\bar{\xx} && [:\widetilde{\lambda}].
\label{con:binary-hamming-second-distance}
\end{align}
\end{subequations}
Since $R_{\bar{\xx}}$ is compact and $Q$ is finite on $P$, problem~\eqref{opt:binary-hamming-second-term} is feasible and has a finite optimal value for every fixed $\widetilde{\vec\mu}$. With nonnegative multipliers $\widetilde{\uu}$, $\widetilde{\vec\gamma}$, and $\widetilde{\lambda}$ for constraints~\eqref{con:binary-hamming-second-recourse}--\eqref{con:binary-hamming-second-distance}, respectively, the dual problem is
\begin{subequations}\label{opt:binary-hamming-second-term-dual}
\begin{align}
\max_{\widetilde{\uu},\widetilde{\vec\gamma}\ge\vzero,\;\widetilde{\lambda}\ge0}\quad
&\widetilde{\uu}^{\top}\bb+\widetilde{\vec\gamma}^{\top}\dd
+\left(1+\vec{\rho}_{\bar{\xx}}^{\top}\bar{\xx}\right)\widetilde{\lambda}
\label{obj:binary-hamming-second-term-dual}\\
\text{s.t.}\qquad
&W^{\top}\widetilde{\uu}\le\ff
\label{con:binary-hamming-second-dual-recourse}\\
&T^{\top}\widetilde{\uu}+D^{\top}\widetilde{\vec\gamma}
+\widetilde{\lambda}\vec{\rho}_{\bar{\xx}}+\widetilde{\vec\mu}=\vzero.
\label{con:binary-hamming-second-dual-stationarity}
\end{align}
\end{subequations}

By weak duality, any feasible solution to~\eqref{opt:binary-hamming-second-term-dual} provides a lower bound on the minimum in~\eqref{eq:binary-hamming-second-term-validity}. Thus, requiring $\widetilde v$ not to exceed this objective value guarantees validity on $\mathcal{H}_1(\bar{\xx})$. Conversely, if the cut is valid on $\mathcal{H}_1(\bar{\xx})$, strong duality gives an optimal dual solution whose objective value equals that minimum and hence bounds $\widetilde v$ from above. Combining dual feasibility and this bound with condition~\eqref{con:binary-hamming-anchor-validity} for the first term gives the coefficient set of all affine cuts valid on $\cut_{\bar{\xx}}^{\mathrm{H}}$:
\begin{equation}
\begin{aligned}
\Lambda_{\bar{\xx}}^{\mathrm{H}}
\coloneqq
\left\{(\widetilde v,\widetilde{\vec\mu})
\in\mathbb{R}\times\mathbb{R}^n
\;\middle|\;
\begin{aligned}
&\exists\ \widetilde{\uu},\widetilde{\vec\gamma}\ge\vzero,
\;\widetilde{\lambda}\ge0
\quad\text{such that}\quad
W^{\top}\widetilde{\uu}\le\ff\\
&T^{\top}\widetilde{\uu}
+D^{\top}\widetilde{\vec\gamma}
+\widetilde{\lambda}\vec{\rho}_{\bar{\xx}}
+\widetilde{\vec\mu}=\vzero\\
&\widetilde v+\widetilde{\vec\mu}^{\top}\bar{\xx}
\le Q(\bar{\xx})\\
&\widetilde v
\le\widetilde{\uu}^{\top}\bb
+\widetilde{\vec\gamma}^{\top}\dd
+\left(1+\vec{\rho}_{\bar{\xx}}^{\top}\bar{\xx}\right)\widetilde{\lambda}
\end{aligned}
\right\}.
\end{aligned}
\label{eq:binary-hamming-valid-coefficient-set}
\end{equation}
The multiplier $\widetilde{\lambda}$ associated with the Hamming inequality provides additional potential in selecting the cut slope. Under tightness at $\bar{\xx}$, the slopes in $\Lambda_{\bar{\xx}}^{\mathrm{H}}$ form exactly $\mathcal{M}_{\mathrm{H}}(\bar{\xx})$, and setting $\widetilde{\lambda}=0$ reduces them to $\partial Q_P(\bar{\xx})$ by LP duality on $P$. Because the first term is a single fiber with known value $Q(\bar{\xx})$, its validity reduces to the single inequality~\eqref{con:binary-hamming-anchor-validity}. Hence, $\Lambda_{\bar{\xx}}^{\mathrm{H}}$ requires one set of the subproblem multipliers, whereas a generic cut-generation problem for a two-term disjunction uses a separate set of the subproblem multipliers for each term.

To obtain a cut tight at the current master solution $\bar{\xx}$, we maximize its value at $\bar{\xx}$ over $\Lambda_{\bar{\xx}}^{\mathrm{H}}$. This gives the Hamming Benders cut-generation problem:
\begin{align}
\max_{(\widetilde v,\widetilde{\vec\mu})\in\Lambda_{\bar{\xx}}^{\mathrm{H}}}\quad
&\widetilde v+\widetilde{\vec\mu}^{\top}\bar{\xx}.
\tag{$\mbox{H-BCG}$}\label{opt:binary-hamming-ordinary-generation}
\end{align}
However, it does not necessarily generate a cut with strong lower bounds at other feasible $\xx$. In the following, we choose a reference point $\hat{\xx}$ and \emph{rotate} the cut plane upward by maximizing its value at this point, while keeping the cut valid on $\cut_{\bar{\xx}}^{\mathrm{H}}$ and tight at $\bar{\xx}$.

\subsection{Slope Selection with Dominance}

For the family of cuts valid on $\cut_{\bar{\xx}}^{\mathrm{H}}$, a cut $\eta\ge\ell(\xx)$ is \emph{Pareto-optimal} on $X$ if no other cut $\eta\ge\ell'(\xx)$ satisfies $\ell'(\xx)\ge\ell(\xx)$ for every $\xx\in X$, with strict inequality for at least one $\xx\in X$. Given a reference point $\hat{\xx}\in\conv(X)$, we solve the Pareto cut-generation problem:
\begin{align}
\max_{(\widetilde v,\widetilde{\vec\mu})\in\Lambda_{\bar{\xx}}^{\mathrm{H}}}\quad
&\widetilde v+\widetilde{\vec\mu}^{\top}\hat{\xx}
\tag{$\mbox{H-PCGP}$}\label{obj:binary-hamming-pareto-selection}\\
\text{s.t.}\quad\;
&\widetilde v+\widetilde{\vec\mu}^{\top}\bar{\xx}=Q(\bar{\xx}),
\label{con:binary-hamming-pareto-tightness}
\end{align}
where constraint~\eqref{con:binary-hamming-pareto-tightness} requires every candidate cut to pass through $(\bar{\xx},Q(\bar{\xx}))$, which serves as a fixed \emph{pivot}. Changing the slope $\widetilde{\vec\mu}$ rotates the cut hyperplane about this pivot while preserving tightness at $\bar{\xx}$. The Hamming disjunction can \emph{enlarge} the range of admissible rotations, and the reference point determines the rotation \emph{direction}. Since $\hat{\xx}\in\conv(X)$, write $\hat{\xx}=\sum_{\vec{s}\in X}\alpha_{\vec{s}}\vec{s}$ with $\alpha_{\vec{s}}\ge0$ and $\sum_{\vec{s}\in X}\alpha_{\vec{s}}=1$. Then,
\begin{equation}
\widetilde v+\widetilde{\vec\mu}^{\top}\hat{\xx}=\sum_{\vec{s}\in X}\alpha_{\vec{s}}(\widetilde v+\widetilde{\vec\mu}^{\top}\vec{s}),
\label{eq:binary-reference-average}
\end{equation}
so maximizing the cut value at $\hat{\xx}$ in~\eqref{obj:binary-hamming-pareto-selection} maximizes a weighted average of the cut values at feasible binary master solutions.

\begin{proposition}[Pareto optimality;~\citet{magnanti1981accelerating}]\label{prop:binary-hamming-pareto-selection}
Let $\hat{\xx}\in\operatorname{relint}(\conv(X))$ be a reference point. Problem~\eqref{obj:binary-hamming-pareto-selection} attains a finite optimum, and every optimal solution defines a cut that is Pareto-optimal on $X$ among all affine cuts valid on $\cut_{\bar{\xx}}^{\mathrm{H}}$.
\end{proposition}

Problem~\eqref{obj:binary-hamming-pareto-selection} reduces to the cut-selection problem of~\citet{magnanti1981accelerating} when $\widetilde{\vec\gamma}=\vzero$ and $\widetilde{\lambda}=0$. Under these restrictions, the problem selects a \emph{Magnanti--Wong cut} by maximizing the cut value at $\hat{\xx}$ over all ordinary Benders cuts tight at $\bar{\xx}$. Imposing only $\widetilde{\lambda}=0$ admits all cuts valid on $P$ and tight at $\bar{\xx}$, but the optimal value remains unchanged by Proposition~\ref{prop:binary-tight-slope-hierarchy}. Thus, any strict improvement over the Magnanti--Wong cut at $\hat{\xx}$ comes from the Hamming disjunction and requires $\widetilde{\lambda}>0$ in every optimal solution.

However, Pareto optimality does not guarantee that the selected cut dominates the ordinary Benders cut $\ell^0$ at every feasible binary master solution. Thus, we require the selected cut to \emph{dominate} $\ell^0$, i.e., $\ell_{\widetilde{\vec\mu}}(\xx)\ge\ell^0(\xx)$ for every $\xx\in[0,1]^n$, so that optimizing the bound at $\hat{\xx}$ cannot weaken the ordinary bound at any point of $X$. Before adding this requirement, we simplify~\eqref{obj:binary-hamming-pareto-selection} in two steps. First, the tightness constraint~\eqref{con:binary-hamming-pareto-tightness} determines the intercept as $\widetilde v=Q(\bar{\xx})-\widetilde{\vec\mu}^{\top}\bar{\xx}$. Substituting this expression into the last inequality in~\eqref{eq:binary-hamming-valid-coefficient-set} and using stationarity~\eqref{con:binary-hamming-second-dual-stationarity} eliminates the intercept and yields the constraint~\eqref{con:binary-hssp-intercept}. Second, we express the objective as the improvement over the ordinary cut at $\hat{\xx}$. Since both $\ell_{\widetilde{\vec\mu}}$ and $\ell^0$ are tight at $\bar{\xx}$, this improvement is $\ell_{\widetilde{\vec\mu}}(\hat{\xx})-\ell^0(\hat{\xx})=(\widetilde{\vec\mu}-\vec\mu^0)^{\top}(\hat{\xx}-\bar{\xx})$.
Adding linear constraints for dominance gives the \mbox{Hamming slope-selection problem:}
\begin{subequations}\label{opt:binary-hamming-slope-selection}
\begin{align}
\max_{\substack{\widetilde{\vec\mu}\in\mathbb{R}^n,\;\widetilde{\uu},\widetilde{\vec\gamma}\ge\vzero,\;\widetilde{\lambda}\ge0}}\quad
&(\widetilde{\vec\mu}-\vec\mu^0)^{\top}(\hat{\xx}-\bar{\xx})
\tag{$\mbox{H-SSP}$}\label{obj:binary-hamming-slope-selection}\\
\text{s.t.}\qquad\quad
&W^{\top}\widetilde{\uu}\le\ff\label{con:binary-hssp-recourse}\\
&T^{\top}\widetilde{\uu}+D^{\top}\widetilde{\vec\gamma}+\widetilde{\lambda}\vec{\rho}_{\bar{\xx}}+\widetilde{\vec\mu}=\vzero\label{con:binary-hssp-stationarity}\\
&\widetilde{\uu}^{\top}(\bb-T\bar{\xx})+\widetilde{\vec\gamma}^{\top}(\dd-D\bar{\xx})+\widetilde{\lambda}\ge Q(\bar{\xx})\label{con:binary-hssp-intercept}\\
&(1-2\bar{x}_j)(\widetilde\mu_j-\mu_j^0)\ge0
&&\forall j=1,\ldots,n.\label{con:binary-hssp-dominance}
\end{align}
\end{subequations}
Constraints~\eqref{con:binary-hssp-dominance} impose sign restrictions on the slope changes. When $\bar{x}_j=0$, the constraints require $\widetilde\mu_j\ge\mu_j^0$; when $\bar{x}_j=1$, the constraints require $\widetilde\mu_j\le\mu_j^0$. For $\xx\in[0,1]^n$, the difference $x_j-\bar{x}_j$ is nonnegative in the first case and nonpositive in the second. Thus, each coordinate contributes a nonnegative amount to the difference between the two cut values:
\begin{align}
\ell_{\widetilde{\vec\mu}}(\xx)-\ell^0(\xx)
&=\sum_{j=1}^n(\widetilde\mu_j-\mu_j^0)(x_j-\bar{x}_j)\ge0
&&\forall\xx\in[0,1]^n.
\label{eq:binary-hamming-cut-dominance}
\end{align}
Conversely, dominance at the box vertex obtained by changing only coordinate $j$ of $\bar{\xx}$ requires the corresponding sign restriction. Hence, constraints~\eqref{con:binary-hssp-dominance} are necessary and \mbox{sufficient for dominance.}

\begin{proposition}[Cut selection]\label{prop:binary-hamming-slope-selection}
Problem~\eqref{obj:binary-hamming-slope-selection} is feasible and attains a finite, nonnegative optimum. The feasible slopes are the slopes in $\mathcal{M}_{\mathrm{H}}(\bar{\xx})$ whose cuts dominate $\ell^0$ throughout $[0,1]^n$. If the optimal value is positive, the selected cut strictly improves the bound at $\hat{\xx}$ and at some binary point distinct from $\bar{\xx}$.
\end{proposition}

\proof{Proof.}
By the construction of~\eqref{eq:binary-hamming-valid-coefficient-set} and the elimination of the intercept preceding~\eqref{obj:binary-hamming-slope-selection}, constraints~\eqref{con:binary-hssp-recourse}--\eqref{con:binary-hssp-intercept} hold for some multipliers if and only if $\widetilde{\vec\mu}\in\mathcal{M}_{\mathrm{H}}(\bar{\xx})$. Constraints~\eqref{con:binary-hssp-dominance} characterize dominance by the argument following~\eqref{eq:binary-hamming-cut-dominance}.

Since $\vec\mu^0\in\partial Q(\bar{\xx})\subseteq\mathcal{M}_{\mathrm{H}}(\bar{\xx})$ by~\eqref{eq:binary-hamming-hierarchy} and $\ell^0$ dominates itself, $\vec\mu^0$ is feasible with objective zero. Every feasible slope lies in $\mathcal{M}_{\mathrm{H}}(\bar{\xx})\subseteq\partial Q_X(\bar{\xx})$. Thus, the objective is at most $\max_{\vec\mu\in\partial Q_X(\bar{\xx})}\ell_{\vec\mu}(\hat{\xx})-\ell^0(\hat{\xx})<+\infty$ by Proposition~\ref{prop:binary-tight-slope-hierarchy}. Hence, \eqref{obj:binary-hamming-slope-selection} attains a finite, nonnegative optimum. If the optimal value is positive, the improvement $\ell_{\widetilde{\vec\mu}}(\hat{\xx})-\ell^0(\hat{\xx})$ is positive. By~\eqref{eq:binary-reference-average}, it is a weighted average of the gains on $X$, which are nonnegative by dominance and zero at $\bar{\xx}$. Hence, the improvement is positive at some binary point other than $\bar{\xx}$.
\Halmos\endproof

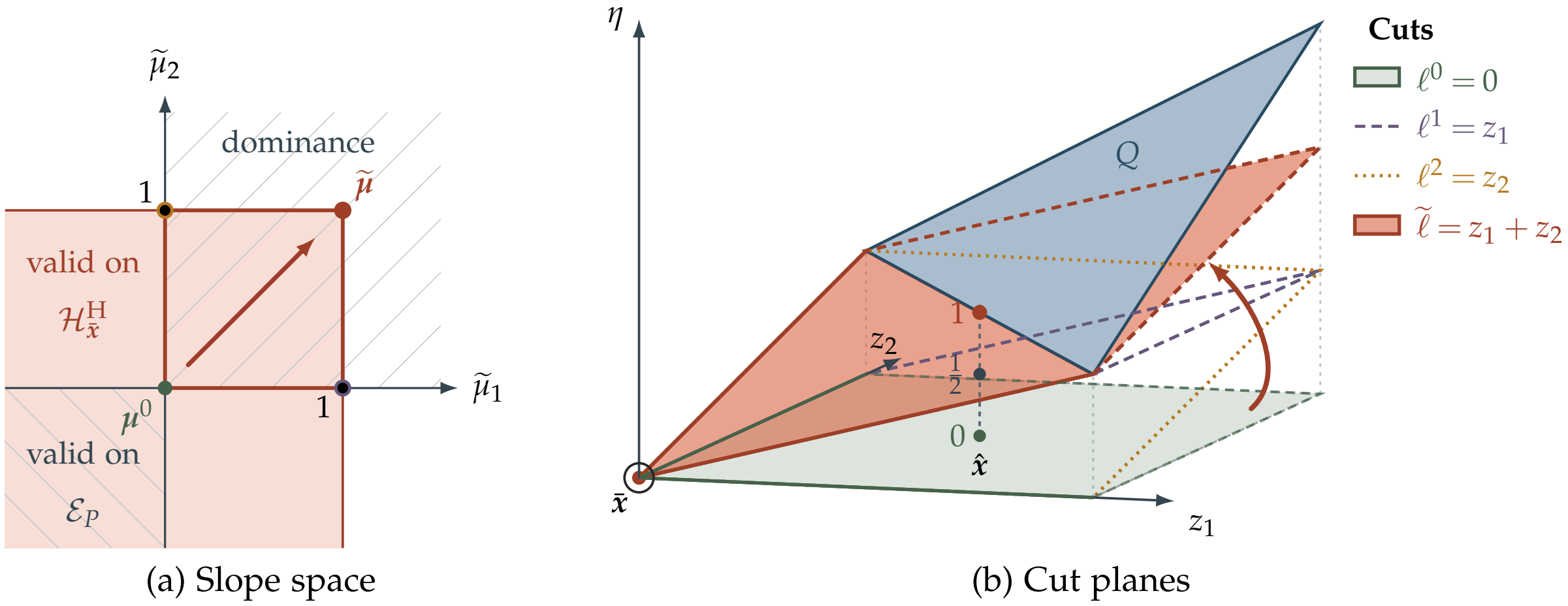
\begin{figure}[htpb]
\vspace{-.3cm}
\centering
\caption{Cut selection at $\hat{\xx}=(\tfrac12,\tfrac12)$ in Example~\ref{ex:binary-hamming-cut-selection}.}
\label{fig:binary-hamming-example-slope-selection}
\definecolor{cutblue}{HTML}{4D7699}
\definecolor{cutbluedark}{HTML}{284B63}
\definecolor{cutorange}{HTML}{D95F3B}
\definecolor{cutorangedark}{HTML}{9F3F28}
\definecolor{cutgray}{HTML}{A7B0B8}
\definecolor{cutedge}{HTML}{34454F}
\definecolor{cutgreen}{HTML}{6F8F72}
\definecolor{cutgreendark}{HTML}{45624A}
\definecolor{cutpurpled}{HTML}{66577D}
\definecolor{cutgold}{HTML}{B7791F}
\tikzset{font=\footnotesize}
\subfloat[Slope space]{%
\label{subfig:binary-hamming-selection-slopes}%
\begin{minipage}[b]{0.36\textwidth}
\centering
\begin{tikzpicture}[x=1.8cm,y=1.8cm,
slope axis/.style={draw=cutedge,line width=0.6pt,-{Latex[length=1.8mm,width=1.3mm]}},
slope objective/.style={draw=cutorangedark,line width=1.3pt,line cap=round,-{Latex[length=2.1mm,width=1.5mm]}},
hammingbound/.style={draw=cutorangedark,line width=0.7pt},
feasiblebound/.style={draw=cutorangedark,line width=1.1pt},
regionhatch/.style={draw=cutedge!34,line width=0.24pt},
regionlabel/.style={align=center,inner sep=1pt}]
\def\slopelo{-0.90}
\def\slopehi{1.55}
\fill[cutorange!20] (\slopelo,\slopelo) rectangle (1,1);
\begin{scope}
\clip (0,0) rectangle (\slopehi,\slopehi);
\foreach \offset in {-1.8,-1.5,...,1.8}{
\draw[regionhatch] (\offset,0) -- ({\offset+1.8},1.8);
}
\end{scope}
\begin{scope}
\clip (\slopelo,\slopelo) rectangle (0,0);
\foreach \offset in {-1.8,-1.5,...,0}{
\draw[regionhatch] (\offset,0) -- ({\offset+0.9},-0.9);
}
\end{scope}

\draw[slope axis] (\slopelo,0) -- (\slopehi+0.10,0) node[right] {$\widetilde\mu_1$};
\draw[slope axis] (0,\slopelo) -- (0,\slopehi+0.10) node[above] {$\widetilde\mu_2$};
\draw[hammingbound] (\slopelo,1) -- (0,1);
\draw[hammingbound] (1,\slopelo) -- (1,0);
\draw[feasiblebound] (0,0) rectangle (1,1);
\node[anchor=north east,xshift=-1pt,inner sep=2pt] at (1,0) {$1$};
\node[anchor=south east,xshift=-1pt,inner sep=2pt] at (0,1) {$1$};

\draw[slope objective] (0.13,0.13) -- (0.85,0.85);
\node[regionlabel,text=cutorangedark] at (-0.46,0.53)
{valid on\\[1pt]$\cut_{\bar{\xx}}^{\mathrm{H}}$};
\node[regionlabel,text=cutedge] at (-0.46,-0.54)
{valid on\\[1pt]$\epi_P$};
\node[regionlabel,text=cutedge] at (0.75,1.39) {dominance};

\filldraw[draw=cutpurpled,line width=0.9pt] (1,0) circle (2.0pt);
\filldraw[draw=cutgold,line width=0.9pt] (0,1) circle (2.0pt);
\fill[cutgreendark] (0,0) circle (2.1pt);
\fill[cutorangedark] (1,1) circle (2.5pt);
\node[anchor=north east,text=cutgreendark,inner sep=2pt] at (-0.02,-0.02) {$\vec\mu^0$};
\node[anchor=south west,text=cutorangedark,inner sep=2pt] at (1.03,1.01)
{$\widetilde{\vec\mu}$};
\end{tikzpicture}
\end{minipage}%
}
\hfill
\subfloat[Cut planes]{%
\label{subfig:binary-hamming-selection-cuts}%
\begin{minipage}[b]{0.62\textwidth}
\centering
\begin{tikzpicture}[
font=\footnotesize,
axisthree/.style={draw=cutedge,line width=0.70pt,-{Latex[length=1.9mm,width=1.30mm]}},
footprint/.style={draw=cutedge!48,fill=none,line width=0.58pt,dash pattern=on 2.5pt off 1.8pt},
projection/.style={draw=cutgray!78,line width=0.52pt,dash pattern=on 1.0pt off 1.6pt},
ordinaryface/.style={draw=none,fill=cutgreen,fill opacity=0.24},
ordinaryedge/.style={draw=cutgreendark,line width=0.96pt},
ordinaryhidden/.style={draw=cutgreendark,draw opacity=0.72,line width=0.78pt,dash pattern=on 2.6pt off 1.8pt},
candidateone/.style={draw=cutpurpled,fill=none,line width=0.88pt,dash pattern=on 3pt off 1.8pt},
candidatetwo/.style={draw=cutgold,fill=none,line width=0.95pt,dash pattern=on 0.8pt off 1.6pt},
selectedfront/.style={draw=cutorangedark,fill=cutorange,fill opacity=0.58,line width=1.02pt},
selectedback/.style={draw=cutorangedark,fill=cutorange,fill opacity=0.58,line width=1.02pt,dash pattern=on 2.8pt off 1.9pt},
selectededge/.style={draw=cutorangedark,line width=1.02pt},
selectedhidden/.style={draw=cutorangedark,line width=1.02pt,dash pattern=on 2.8pt off 1.9pt},
qsurface/.style={draw=cutbluedark,fill=cutblue,fill opacity=0.48,line width=0.86pt},
rotation/.style={draw=cutorangedark,line width=1.45pt,line cap=round,line join=round,-{Latex[length=2.4mm,width=1.6mm]}},
coreline/.style={draw=cutedge!82,line width=0.72pt,dash pattern=on 1.4pt off 1.4pt}
]
\begin{scope}[
x={(4.60cm,-0.20cm)},
y={(2.30cm,1.05cm)},
z={(0cm,1.25cm)}
]
\filldraw[footprint]
(0,0,0) -- (1,0,0) -- (1,1,0) -- (0,1,0) -- cycle;
\draw[projection] (1,0,0) -- (1,0,1);
\draw[projection] (0,1,0) -- (0,1,1);
\draw[projection] (1,1,0) -- (1,1,3);

\filldraw[ordinaryface]
(0,0,0) -- (1,0,0) -- (1,1,0) -- (0,1,0) -- cycle;
\draw[ordinaryedge] (0,0,0) -- (1,0,0);
\draw[ordinaryedge] (0,0,0) -- (0,1,0);
\filldraw[candidateone]
(0,0,0) -- (1,0,1) -- (1,1,1) -- (0,1,0) -- cycle;
\filldraw[candidatetwo]
(0,0,0) -- (1,0,0) -- (1,1,1) -- (0,1,1) -- cycle;

\filldraw[selectedback]
(1,0,1) -- (1,1,2) -- (0,1,1) -- cycle;
\filldraw[selectedfront]
(0,0,0) -- (1,0,1) -- (0,1,1) -- cycle;
\draw[selectededge] (0,0,0) -- (1,0,1);
\draw[selectededge] (0,0,0) -- (0,1,1);

\fill[white] (1,0,1) -- (1,1,3) -- (0,1,1) -- cycle;
\filldraw[qsurface]
(1,0,1) -- (1,1,3) -- (0,1,1) -- cycle;

\draw[candidateone,fill=none]
(0,0,0) -- (1,0,1) -- (1,1,1) -- (0,1,0) -- cycle;
\draw[candidatetwo,fill=none]
(0,0,0) -- (1,0,0) -- (1,1,1) -- (0,1,1) -- cycle;
\draw[selectededge] (0,0,0) -- (1,0,1);
\draw[selectededge] (0,0,0) -- (0,1,1);

\draw[selectedhidden] (1,0,1) -- (1,1,2) -- (0,1,1);
\draw[ordinaryhidden] (1,0,0) -- (1,1,0) -- (0,1,0);

\draw[coreline] (0.5,0.5,0) -- (0.5,0.5,1.08);
\fill[cutgreendark] (0.5,0.5,0) circle (1.8pt);
\fill[cutedge] (0.5,0.5,0.5) circle (1.8pt);
\fill[cutorangedark] (0.5,0.5,1) circle (2.15pt);
\node[anchor=north,inner sep=1pt] at (0.5,0.5,-0.11) {$\hat{\xx}$};
\node[text=cutgreendark,anchor=east,xshift=-3pt,inner sep=0.8pt] at (0.5,0.5,0) {$0$};
\node[text=cutedge,fill opacity=0.94,text opacity=1,anchor=east,xshift=-3pt,inner sep=0.8pt]
at (0.5,0.5,0.50) {$\tfrac12$};
\node[text=cutorangedark,anchor=east,xshift=-3pt,inner sep=0.8pt]
at (0.5,0.5,1.00) {$1$};

\node[text=cutbluedark,inner sep=1pt]
at (0.65,0.85,2) {$Q$};

\fill[cutorangedark] (0,0,0) circle (2.0pt);
\node[anchor=north east,xshift=-2pt,yshift=-2pt,inner sep=1pt] at (0,0,-0.04) {$\bar{\xx}$};

\draw[ordinaryedge] (0,0,0) -- (1,0,0);
\draw[ordinaryedge] (0,0,0) -- (0,1,0);
\draw[axisthree] (1,0,0) -- (1.18,0,0)
node[below right] {$z_1$};
\draw[axisthree] (0,1,0) -- (0,1.16,0)
node[above left,fill opacity=0.76,text opacity=1,inner sep=0.7pt] {$z_2$};
\draw[axisthree] (0,0,0) -- (0,0,3.72) node[left] {$\eta$};
\draw[black!85,line width=0.7pt] (0,0,0) circle[radius=4.2pt];
\end{scope}

\draw[rotation] (6.20,0.70)
.. controls (6.58,1.04) and (6.26,1.73) .. (5.75,2.20);

\begin{scope}[font=\fontsize{9}{11}\selectfont]
\node[anchor=west,font=\fontsize{9}{11}\selectfont\bfseries] at (7.25,4.55) {Cuts};
\filldraw[ordinaryface,ordinaryedge] (7.25,3.97) rectangle (7.70,4.15);
\node[text=cutgreendark,anchor=west,inner sep=1pt] at (7.83,4.06) {$\ell^0=0$};
\draw[candidateone] (7.25,3.56) -- (7.70,3.56);
\node[text=cutpurpled,anchor=west,inner sep=1pt] at (7.83,3.56) {$\ell^1=z_1$};
\draw[candidatetwo] (7.25,3.06) -- (7.70,3.06);
\node[text=cutgold,anchor=west,inner sep=1pt] at (7.83,3.06) {$\ell^2=z_2$};
\filldraw[selectedfront] (7.25,2.47) rectangle (7.70,2.65);
\node[text=cutorangedark,anchor=west,inner sep=1pt] at (7.83,2.56) {$\widetilde\ell=z_1+z_2$};
\end{scope}
\end{tikzpicture}
\end{minipage}%
}
\vspace{-.5cm}
\end{figure}

\begin{example}[Example~\ref{ex:binary-hamming-cut-generation}, continued]\label{ex:binary-hamming-cut-selection}
By Example~\ref{ex:binary-hamming-cut-generation}, $\mathcal{M}_{\mathrm{H}}(\bar{\xx})=(-\infty,1]^2$, and each slope $\widetilde{\vec\mu}$ gives the cut $\eta\ge\widetilde\mu_1z_1+\widetilde\mu_2z_2$. Requiring the cut to dominate the ordinary cut $\ell^0=0$ further imposes $\widetilde\mu_1,\widetilde\mu_2\ge0$. For the reference point $\hat{\xx}=(\tfrac12,\tfrac12)$, problem~\eqref{obj:binary-hamming-slope-selection} reduces to $\max\{(\widetilde\mu_1+\widetilde\mu_2)/2 \mid \widetilde{\vec\mu} \in [0,1]^2\}$ and maximizes the cut value at $\hat{\xx}$. Figure~\ref{subfig:binary-hamming-selection-slopes} shows the feasible slope set $[0,1]^2$, with the arrow pointing in the objective direction $\hat{\xx}-\bar{\xx}$. Its four vertices correspond to the cuts $\ell^0=0$, $\ell^1=z_1$, $\ell^2=z_2$, and $\widetilde\ell=z_1+z_2$ in Figure~\ref{subfig:binary-hamming-selection-cuts}. At $\hat{\xx}$, the cut values are $0$, $\tfrac12$, $\tfrac12$, and $1$, respectively. Therefore, $\widetilde{\vec\mu}=(1,1)$ is the unique optimal slope that gives the cut $\eta\ge z_1+z_2$. This rotates the cut from $\ell^0=0$ to $\widetilde\ell=z_1+z_2$.
\Halmos\end{example}

\section{Hamming Neighborhoods}\label{sec:binary-hamming-neighborhoods}
The formulation in Section~\ref{sec:binary-integral-valid-cut-generation} requires an explicit evaluation of $Q$ only at the current binary solution $\bar{\xx}$ of the master problem. However, fractional points in $R_{\bar{\xx}}$ can still limit the strength of the cuts on $X$. We now evaluate $Q$ at every feasible binary point in a Hamming neighborhood of $\bar{\xx}$. Including the corresponding epigraph fibers in the disjunction allows us to shrink the residual region without excluding any feasible binary point.

Fix an integer radius $r\in\{0,\ldots,n\}$ and let $\mathcal{A}_r(\bar{\xx})\coloneqq\{\vec{s}\in X\mid h_{\bar{\xx}}(\vec{s})\le r\}$ be the set of feasible binary points within Hamming distance $r$ of $\bar{\xx}$. Every other feasible binary point has a Hamming distance of at least $r+1$ and therefore lies in the residual region $R_{\bar{\xx}}^r\coloneqq\{\zz\in P\mid h_{\bar{\xx}}(\zz)\ge r+1\}$. Thus, the disjunction $(\zz\in\mathcal{A}_r(\bar{\xx}))\vee(\zz\in R_{\bar{\xx}}^r)$ covers $X$ and excludes every fractional point with $h_{\bar{\xx}}(\zz)<r+1$. The convex hull of the evaluated fibers and the epigraph over the residual region is
\begin{equation}
\cut_{\bar{\xx}}^{\mathrm{H},r}
\coloneqq
\conv\left(
\bigcup_{\vec{s}\in\mathcal{A}_r(\bar{\xx})}\epi_P(\vec{s})
\;\cup\;
\left\{(\zz,\eta)\in\epi_P\;\middle|\;\zz\in R_{\bar{\xx}}^r\right\}
\right).
\label{eq:binary-hamming-neighborhood-hull}
\end{equation}

\begin{proposition}[Neighborhood refinement]\label{prop:binary-hamming-neighborhood-refinement}
The sets in~\eqref{eq:binary-hamming-neighborhood-hull} satisfy $\cut_{\bar{\xx}}^{\mathrm{H},0}=\cut_{\bar{\xx}}^{\mathrm{H}}$ and
\begin{equation}
\cut_X
=\cut_{\bar{\xx}}^{\mathrm{H},n}
=\cut_{\bar{\xx}}^{\mathrm{H},n-1}
\subseteq\cdots
\subseteq\cut_{\bar{\xx}}^{\mathrm{H},1}
\subseteq\cut_{\bar{\xx}}^{\mathrm{H},0}
\subseteq\epi_P.
\label{eq:binary-hamming-neighborhood-hierarchy}
\end{equation}
\end{proposition}

\proof{Proof.}
For $r<n$, the residual region shrinks to $R_{\bar{\xx}}^{r+1}\subseteq R_{\bar{\xx}}^r$, and every point of $\mathcal{A}_{r+1}(\bar{\xx})\setminus\mathcal{A}_r(\bar{\xx})$ has Hamming distance $r+1$ and thus lies in $R_{\bar{\xx}}^r$. Each term of the union defining $\cut_{\bar{\xx}}^{\mathrm{H},r+1}$ is therefore contained in the union defining $\cut_{\bar{\xx}}^{\mathrm{H},r}$, and convexification gives $\cut_{\bar{\xx}}^{\mathrm{H},r+1}\subseteq\cut_{\bar{\xx}}^{\mathrm{H},r}$. At $r=0$, $\mathcal{A}_0(\bar{\xx})=\{\bar{\xx}\}$ and $R_{\bar{\xx}}^0=R_{\bar{\xx}}$, so~\eqref{eq:binary-hamming-neighborhood-hull} reduces to~\eqref{eq:binary-hamming-hull}, which lies in $\epi_P$ by~\eqref{eq:binary-hamming-hierarchy}. At $r=n$, $\mathcal{A}_n(\bar{\xx})=X$ and $R_{\bar{\xx}}^n=\varnothing$ because $h_{\bar{\xx}}\le n$ on $P$. At $r=n-1$, the condition $h_{\bar{\xx}}(\zz)\ge n$ forces $\zz=\vec{1}-\bar{\xx}$, so the residual term is the fiber at $\vec{1}-\bar{\xx}$ if this point is feasible and is empty otherwise. In both cases, the union consists exactly of the fibers over $X$, and its convex hull is $\cut_X$.
\Halmos\endproof

For each evaluated neighbor $\vec{s}\in\mathcal{A}_r(\bar{\xx})\setminus\{\bar{\xx}\}$, we impose the validity constraint $\widetilde{\vec\mu}^{\top}(\vec{s}-\bar{\xx})\le Q(\vec{s})-Q(\bar{\xx})$. When $R_{\bar{\xx}}^r\ne\varnothing$, we replace constraint~\eqref{con:binary-hamming-second-distance} in problem~\eqref{opt:binary-hamming-second-term} with $\vec{\rho}_{\bar{\xx}}^{\top}\zz\ge r+1+\vec{\rho}_{\bar{\xx}}^{\top}\bar{\xx}$. The dual feasibility constraints are unchanged, and the dual objective increases by $r\widetilde{\lambda}$. Applying the same duality argument, therefore, replaces the term $\widetilde{\lambda}$ in~\eqref{con:binary-hssp-intercept} by $(r+1)\widetilde{\lambda}$.

Fix the ordinary slope $\vec\mu^0$ and a reference point $\hat{\xx}\in\conv(X)$. Combining these validity conditions with the objective and dominance constraints of~\eqref{obj:binary-hamming-slope-selection} gives
\begin{subequations}
\begin{align}
\max_{\substack{\widetilde{\vec\mu}\in\mathbb{R}^n,\;
\widetilde{\uu},\widetilde{\vec\gamma}\ge\vzero,\;\widetilde{\lambda}\ge0}}
\quad
&(\widetilde{\vec\mu}-\vec\mu^0)^{\top}(\hat{\xx}-\bar{\xx})
\tag{$\mbox{H-SSP}_r$}\label{obj:binary-hamming-neighborhood-selection}\\
\text{s.t.}\qquad\quad
&W^{\top}\widetilde{\uu}\le\ff
\label{con:binary-hamming-neighborhood-recourse}\\
&T^{\top}\widetilde{\uu}+D^{\top}\widetilde{\vec\gamma}
+\widetilde{\lambda}\vec{\rho}_{\bar{\xx}}+\widetilde{\vec\mu}=\vzero
\label{con:binary-hamming-neighborhood-stationarity}\\
&\widetilde{\uu}^{\top}(\bb-T\bar{\xx})
+\widetilde{\vec\gamma}^{\top}(\dd-D\bar{\xx})
+(r+1)\widetilde{\lambda}\ge Q(\bar{\xx})
\label{con:binary-hamming-neighborhood-intercept}\\
&\widetilde{\vec\mu}^{\top}(\vec{s}-\bar{\xx})
\le Q(\vec{s})-Q(\bar{\xx})
&&\forall\vec{s}\in\mathcal{A}_r(\bar{\xx})\setminus\{\bar{\xx}\}
\label{con:binary-hamming-neighborhood-fibers}\\
&(1-2\bar{x}_j)(\widetilde\mu_j-\mu_j^0)\ge0
&&\forall j=1,\ldots,n.
\label{con:binary-hamming-neighborhood-dominance}
\end{align}
\end{subequations}
If $R_{\bar{\xx}}^r=\varnothing$, we omit constraints~\eqref{con:binary-hamming-neighborhood-recourse}--\eqref{con:binary-hamming-neighborhood-intercept} and the variables $\widetilde{\uu}$, $\widetilde{\vec\gamma}$, and $\widetilde{\lambda}$. At $r=0$, $\mathcal{A}_0(\bar{\xx})\setminus\{\bar{\xx}\}=\varnothing$, so~\eqref{obj:binary-hamming-neighborhood-selection} coincides with~\eqref{obj:binary-hamming-slope-selection} whenever $R_{\bar{\xx}}\ne\varnothing$. Let $\calO(\bar{\xx},\vec\mu^0)\coloneqq\{\vec\mu\in\mathbb{R}^n\mid(1-2\bar{x}_j)(\mu_j-\mu_j^0)\ge0\quad \forall j=1,\ldots,n\}$ be the set of slopes satisfying dominance constraints~\eqref{con:binary-hamming-neighborhood-dominance}.

\begin{proposition}[Neighborhood cut selection]\label{prop:binary-hamming-neighborhood-selection}
For every $r\in\{0,\ldots,n\}$, the conclusions of Proposition~\ref{prop:binary-hamming-slope-selection} hold for~\eqref{obj:binary-hamming-neighborhood-selection} with $\cut_{\bar{\xx}}^{\mathrm{H}}$ replaced by $\cut_{\bar{\xx}}^{\mathrm{H},r}$. Moreover, for fixed $\bar{\xx}$, $\vec\mu^0$, and $\hat{\xx}$, the optimal value is nondecreasing in $r$, and for $r\ge n-1$, the feasible slope set is $\partial Q_X(\bar{\xx})\cap\calO(\bar{\xx},\vec\mu^0)$.
\end{proposition}

\proof{Proof.}

The proof of Proposition~\ref{prop:binary-hamming-slope-selection} relies on three properties of $\cut_{\bar{\xx}}^{\mathrm{H}}$: the constraints of~\eqref{obj:binary-hamming-slope-selection} other than~\eqref{con:binary-hssp-dominance} characterize the slopes of cuts that are valid on $\cut_{\bar{\xx}}^{\mathrm{H}}$ and tight at $\bar{\xx}$; $\cut_X\subseteq\cut_{\bar{\xx}}^{\mathrm{H}}\subseteq\epi_P$; and $\cut_{\bar{\xx}}^{\mathrm{H}}$ contains the fiber at $\bar{\xx}$. For $\cut_{\bar{\xx}}^{\mathrm{H},r}$, the first property holds for the constraints of~\eqref{obj:binary-hamming-neighborhood-selection} other than~\eqref{con:binary-hamming-neighborhood-dominance} by the derivation preceding that problem, the second from Proposition~\ref{prop:binary-hamming-neighborhood-refinement}, and the third from $\bar{\xx}\in\mathcal{A}_r(\bar{\xx})$. Hence, the same argument applies. By Proposition~\ref{prop:binary-hamming-neighborhood-refinement}, every cut valid on $\cut_{\bar{\xx}}^{\mathrm{H},r}$ is valid on $\cut_{\bar{\xx}}^{\mathrm{H},r+1}$. Since tightness, dominance, and the objective do not depend on $r$, the feasible slope set grows with $r$, and the optimal value is nondecreasing. For $r\ge n-1$, Proposition~\ref{prop:binary-hamming-neighborhood-refinement} gives $\cut_{\bar{\xx}}^{\mathrm{H},r}=\cut_X$, and~\eqref{eq:restricted-tight-slope} with $S=X$ identifies the feasible slope set as $\partial Q_X(\bar{\xx})\cap\calO(\bar{\xx},\vec\mu^0)$.
\Halmos\endproof

Since $Q(\bar{\xx})$ is already known, using radius $r$ requires at most $|\mathcal{A}_r(\bar{\xx})|-1\le\sum_{i=1}^r\binom{n}{i}$ additional subproblem evaluations. These evaluations are independent of one another, and previously computed values can be reused. Moreover, each evaluated point adds one constraint to~\eqref{obj:binary-hamming-neighborhood-selection}. Consequently, a larger radius can increase both the evaluation cost and the size of the LP formulation, whereas the resulting improvement in the bound at $\hat{\xx}$ may be modest. To balance computational cost and cut strength, we use $r\le 2$ in our experiments.

\section{Integral-Valid Cuts for Mixed-Integer Subproblems}\label{sec:mixed-integer-recourse}

In this section, we extend the proposed methods to problems with mixed-integer subproblems. Let $\mathcal{J}\subseteq\{1,\ldots,n'\}$ index the integer subproblem variables and define $\mathcal{Y}_{\mathcal{J}}\coloneqq\{\yy\in\mathbb{R}_+^{n'}\mid y_j\in\mathbb{Z}\quad\forall j\in\mathcal{J}\}$. The subproblem value function is $Q_{\mathrm{MI}}(\xx)\coloneqq\min\left\{\ff^{\top}\yy\;\middle|\;T\xx+W\yy\ge\bb,\;\yy\in\mathcal{Y}_{\mathcal{J}}\right\}$. We assume throughout this section that the problem data are rational and that $Q_{\mathrm{MI}}$ is finite on $P$.

To describe how the feasible subproblem decisions and their costs vary with the master solution, we let the copy variable $\zz$ range over $P$ and define the joint epigraph
\begin{align}\label{eq:mixed-integer-joint-epigraph}
\mathcal{F}_{P}^{\mathrm{MI}}
\coloneqq
\left\{(\zz,\yy,\vartheta)\in P\times\mathcal{Y}_{\mathcal{J}}\times\mathbb{R}
\;\middle|\;T\zz+W\yy\ge\bb,\;\vartheta\ge\ff^{\top}\yy\right\}.
\end{align}
Benders cuts generated from $\conv(\mathcal{F}_{P}^{\mathrm{MI}})$ underapproximate $Q_{\mathrm{MI}}$ throughout $P$, including fractional master solutions. We further define the corresponding joint epigraph $\mathcal{F}_{X}^{\mathrm{MI}}\coloneqq\mathcal{F}_{P}^{\mathrm{MI}}\cap\{(\zz,\yy,\vartheta)\mid\zz\in X\}$ to incorporate the binary restrictions of the master problem. A Benders cut $\vartheta\ge\ell(\zz)$ is integral-valid if and only if it is valid for $\conv(\mathcal{F}_{X}^{\mathrm{MI}})$.

For $S\in\{X,P\}$, we first take the convex hull of the joint epigraph $\mathcal{F}_{S}^{\mathrm{MI}}$ and then fix the master copy $\zz$ at $\xx$. Minimizing $\vartheta$ over the resulting set defines the auxiliary value function
\begin{subequations}\label{opt:mixed-integer-convex-hull-subproblem}
\begin{align}
Q_S^{\mathrm{MI}}(\xx)\coloneqq
\min_{\zz,\yy,\vartheta}\quad
&\vartheta\\
\mathrm{s.t.}\quad
&(\zz,\yy,\vartheta)\in\conv(\mathcal{F}_{S}^{\mathrm{MI}})
\label{con:mixed-integer-convex-hull}\\
&\zz=\xx && [: \vec\mu].
\label{con:mixed-integer-convex-hull-linking}
\end{align}
\end{subequations}
We extend $Q_S^{\mathrm{MI}}$ by $+\infty$ outside $\conv(S)$. Both LP formulations recover the true subproblem value at every binary master solution $\bar{\xx}\in X$. For a binary $\bar{\xx}$, the facial property~\citep[Theorem~18.3]{rockafellar1970convex} gives $\conv(\mathcal{F}_{S}^{\mathrm{MI}})\cap\{\zz=\bar{\xx}\}=\conv\bigl(\mathcal{F}_{P}^{\mathrm{MI}}\cap\{\zz=\bar{\xx}\}\bigr)$ for $S\in\{X,P\}$. Minimizing the linear objective $\vartheta$ over a set or over the convex hull of that set gives the same optimal value. Hence, $Q_X^{\mathrm{MI}}(\bar{\xx})=Q_P^{\mathrm{MI}}(\bar{\xx})=Q_{\mathrm{MI}}(\bar{\xx})$. By strong duality, an optimal multiplier $\vec\mu$ of~\eqref{con:mixed-integer-convex-hull-linking} at $\xx=\bar{\xx}$ gives the Benders cut $\eta\ge Q_{\mathrm{MI}}(\bar{\xx})+\vec\mu^{\top}(\xx-\bar{\xx})$. The cut underapproximates $Q_S^{\mathrm{MI}}$ on $\conv(S)$ and is valid for $Q_{\mathrm{MI}}$ on $S$, with equality at $\bar{\xx}$. As in~\eqref{eq:restricted-tight-slope}, the full sets of tight slopes valid for $Q_{\mathrm{MI}}$ on $X$ and $P$ are $\partial Q_X^{\mathrm{MI}}(\bar{\xx})$ and $\partial Q_P^{\mathrm{MI}}(\bar{\xx})$, respectively.

An explicit description of either convex hull is generally unavailable. \citet{zou2016nested} generate Lagrangian cuts by dualizing $\zz=\xx$ over $\mathcal{F}_{S}^{\mathrm{MI}}$, which yields a Lagrangian dual problem with the same optimal value as problem~\eqref{opt:mixed-integer-convex-hull-subproblem}. Solving this dual can be computationally expensive because each evaluation of the dual function at a trial multiplier requires solving an MIP subproblem.

Parametric Gomory cuts have been used to strengthen LP relaxations of pure-integer subproblems~\citep{gadesimgesen:12,minjiaosimge:14}, while disjunctive cuts have been used for mixed-binary subproblems~\citep{ntaimotannerdisj:08,ntaimo2010disjunctive}. Furthermore, \citet{chen2011finite} develop a convergent cutting-plane algorithm that generates multi-term disjunctive cuts from nested disjunction trees. 

Any of these methods can be used to strengthen the LP relaxation of the subproblem and thereby obtain an outer approximation of $\conv(\mathcal{F}_{X}^{\mathrm{MI}})$. Let $\mathcal{R}^0$ be the LP relaxation obtained by dropping the integrality restrictions on $\yy$ in~\eqref{eq:mixed-integer-joint-epigraph}, and let $\mathcal{R}^d$ denote the relaxation after $d$ rounds of adding valid inequalities. The resulting relaxations satisfy $\conv(\mathcal{F}_X^{\mathrm{MI}})\subseteq\mathcal{R}^d\subseteq\mathcal{R}^0$. Fixing $\zz=\xx$ in $\mathcal{R}^d$ gives the relaxed value function
\begin{equation}
\underline{Q}^{d}(\xx)
\coloneqq
\min\left\{\vartheta\;\middle|\;(\zz,\yy,\vartheta)\in\mathcal{R}^d,\;\zz=\xx\right\}.
\label{eq:mixed-integer-strengthened-lp-value}
\end{equation}
Then $\underline{Q}^{d}$ is a convex polyhedral lower bound on $Q_{\mathrm{MI}}$ over $X$, with domain $\dom\underline{Q}^{d}=\proj_{\zz}(\mathcal{R}^d)$. An optimal multiplier $\vec\mu^{d}$ of $\zz=\bar{\xx}$ gives the ordinary Benders cut for $\underline{Q}^{d}$
\begin{align}
Q_{\mathrm{MI}}(\xx)
&\ge\underline{Q}^{d}(\xx)
\ge\underline{Q}^{d}(\bar{\xx})
+(\vec\mu^{d})^{\top}(\xx-\bar{\xx})
&&\forall\xx\in X.
\label{eq:mixed-integer-relaxation-cut}
\end{align}
This cut is tight for $\underline{Q}^{d}$ at $\bar{\xx}$, and it is tight for $Q_{\mathrm{MI}}$ if and only if $\underline{Q}^{d}(\bar{\xx})=Q_{\mathrm{MI}}(\bar{\xx})$. A strengthened relaxation can satisfy $\underline{Q}^{d}(\bar{\xx})=Q_{\mathrm{MI}}(\bar{\xx})$ without describing the full convex hull.

However, even when $\underline{Q}^{d}(\bar{\xx})=Q_{\mathrm{MI}}(\bar{\xx})$, the strengthened relaxation can still restrict the slopes. Since $\conv(\mathcal{F}_{X}^{\mathrm{MI}})\subseteq\mathcal{R}^d$, we have $\underline{Q}^{d}\le Q_X^{\mathrm{MI}}$ on $\conv(X)$, and the inequality can be strict at an interior point. As the two functions coincide at $\bar{\xx}$, their slopes satisfy
\begin{equation}
\partial\underline{Q}^{d}(\bar{\xx})
\subseteq\partial Q_X^{\mathrm{MI}}(\bar{\xx}).
\label{eq:mixed-integer-tight-slope-hierarchy}
\end{equation}
The restrictions at fractional master points also yield a lower bound on the slope norm. When $\underline{Q}^{d}(\bar{\xx})=Q_{\mathrm{MI}}(\bar{\xx})$, the subgradient inequality and H\"older's inequality give
\begin{align}
Q_{\mathrm{MI}}(\bar{\xx})-\underline{Q}^{d}(\zz^f)
&\le(\vec\mu^{d})^{\top}(\bar{\xx}-\zz^f)
\le\|\vec\mu^{d}\|_*\,\|\bar{\xx}-\zz^f\|
&&\forall\vec\mu^{d}\in\partial\underline{Q}^{d}(\bar{\xx}),\ \zz^f\in \dom\underline{Q}^{d}\setminus X,
\label{eq:mixed-integer-recourse-slope-bound}
\end{align}
where $\|\cdot\|_*$ is the dual of the chosen norm $\|\cdot\|$. A large positive value gap relative to $\|\bar{\xx}-\zz^f\|$ therefore forces every slope in $\partial\underline{Q}^{d}(\bar{\xx})$ to have a large norm.

Let $\vec{s}$ be a feasible neighbor of $\bar{\xx}$ with $h_{\bar{\xx}}(\vec{s})=1$. Every point $\zz$ strictly between $\bar{\xx}$ and $\vec{s}$ satisfies $0<h_{\bar{\xx}}(\zz)<1$, and the Hamming disjunction removes the validity requirements at these points. For any fixed $\mathcal{R}^d$, we apply the proposed Hamming cut-generation methods with $\underline{Q}^{d}$ in place of $Q$ and $\vec\mu^{d}$ in place of $\vec\mu^0$. Since the disjunction covers $X$, the selected cut satisfies $\widetilde\ell(\xx)\le\underline{Q}^{d}(\xx)\le Q_{\mathrm{MI}}(\xx)$ for every $\xx\in X$. Example~\ref{ex:mixed-integer-recourse-steep-slope} shows how the Hamming disjunction can improve the bound at $\vec{s}$ even when the relaxation is exact at both $\bar{\xx}$ and $\vec{s}$.

\begin{example}[Value recovery and available slopes]\label{ex:mixed-integer-recourse-steep-slope}
Consider the value function $Q_{\mathrm{MI}}(x)=\min\{-y\mid4x+3y\le6,\;y\in\{0,1,2\}\}$ with $P=[0,1]$ and $X=\{0,1\}$. The corresponding convex-hull value functions on $P$ are $Q_P^{\mathrm{MI}}(x)=\max\{-2+\tfrac43x,\;4(x-1)\}$ and $Q_X^{\mathrm{MI}}(x)=2(x-1)$.
The initial LP relaxation has value $\underline{Q}^{\,0}(x)=-2+\tfrac43x$. For any rational $a\ge4$, the inequality $az+y\le a$ is valid for $\mathcal{F}_{P}^{\mathrm{MI}}$: $y=0$ permits $z\le1$, $y=1$ permits $z\le\tfrac34$, and $y=2$ requires $z=0$. Adding this inequality gives $\underline{Q}^{\,1}(x)=\max\{-2+\tfrac43x,\;a(x-1)\}$. At the current master solution $\bar{x}=1$, the strengthened relaxation recovers the true value, $\underline{Q}^{\,1}(1)=Q_{\mathrm{MI}}(1)=0$.

\paragraph{Ordinary Benders cuts.} Every cut tight at $\bar{x}=1$ has the form $\eta\ge\mu(x-1)$. The three slope sets are $\partial\underline{Q}^{\,1}(1)=[a,+\infty)$, $\partial Q_P^{\mathrm{MI}}(1)=[4,+\infty)$, and $\partial Q_X^{\mathrm{MI}}(1)=[2,+\infty)$. The inclusion in~\eqref{eq:mixed-integer-tight-slope-hierarchy} is strict even when $\underline{Q}^{\,1}=Q_P^{\mathrm{MI}}$ on $P$. The minimum slope available from $\underline{Q}^{\,1}$ is $a$, which can be large.

\paragraph{Hamming disjunction.} At $\bar{x}=1$, the Hamming disjunction reduces to $\{z=0\}\vee\{z=1\}$. The strengthened relaxation is exact at both binary points, so the Hamming epigraph hull $\cut_{\bar{\xx}}^{\mathrm{H}}$ equals the binary epigraph hull and admits every slope $\widetilde\mu\ge2$. Figure~\ref{fig:mixed-integer-recourse-hamming-slope} shows the three value functions and the selected cuts for $a=8$. Maximizing the cut value at $\hat{x}=\tfrac12$ selects the smallest slope in each family: $a$, $4$, and $2$, respectively. The curved arrow shows rotation about the circled point $(1,0)$. At $x=0$, the Hamming cut raises the lower bound from $-a$ to $-2=Q_{\mathrm{MI}}(0)$.
\Halmos\end{example}
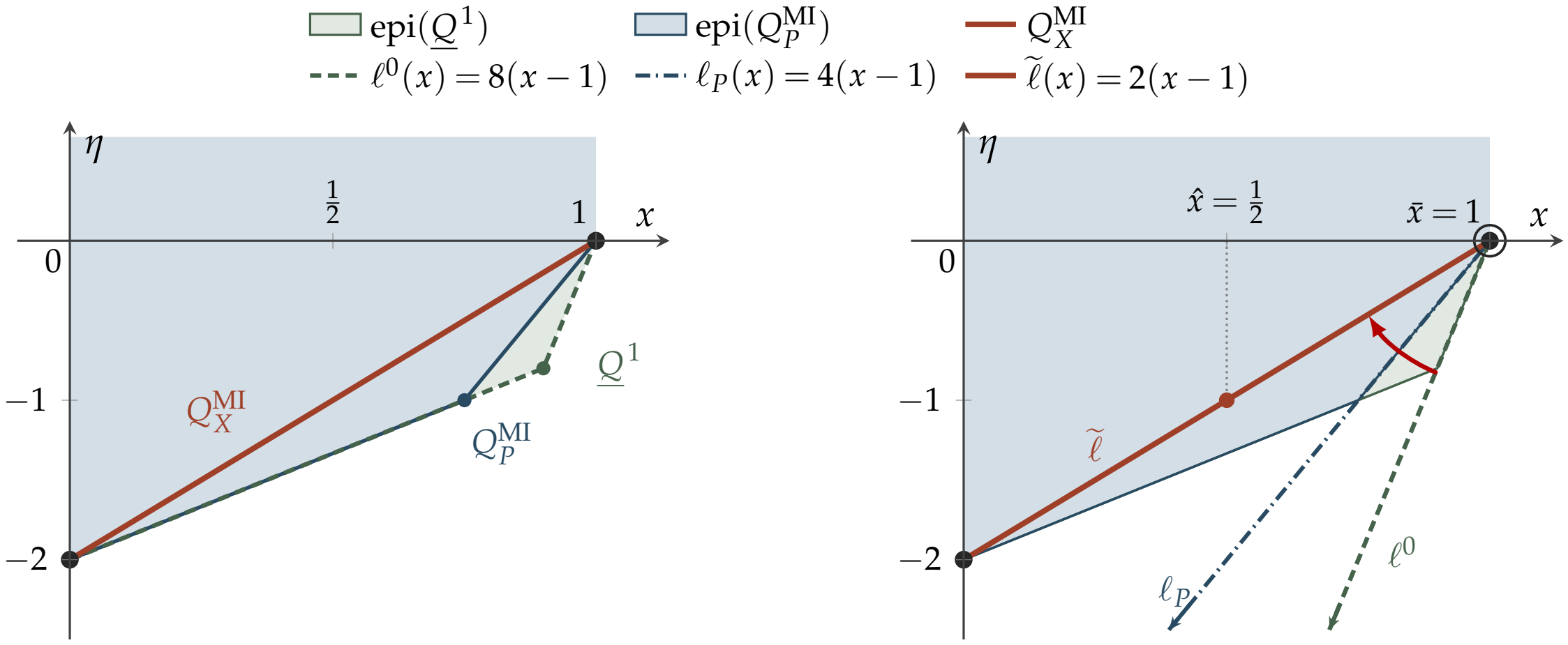
\begin{figure}[htbp]
\vspace{-.3cm}
\centering
\caption{Equal values at $\bar{x}=1$ and different available slopes in Example~\ref{ex:mixed-integer-recourse-steep-slope}.}
\label{fig:mixed-integer-recourse-hamming-slope}
\vspace{2pt}
\definecolor{mirecblue}{HTML}{4D7699}
\definecolor{mirecbluedark}{HTML}{284B63}
\definecolor{mirecgreen}{HTML}{6F8F72}
\definecolor{mirecgreendark}{HTML}{45624A}
\definecolor{mirecorange}{HTML}{D95F3B}
\definecolor{mirecorangedark}{HTML}{9F3F28}
\pgfplotslegendfromname{mireclegend}
\par\smallskip
\subfloat[Relaxation and convex-hull value functions]{%
\label{subfig:mixed-integer-relaxations}%
\begin{minipage}[b]{0.48\textwidth}
\centering
\begin{tikzpicture}
\begin{axis}[
axis lines=middle,
axis line style={black!75,line width=0.6pt},
xlabel={$x$},ylabel={$\eta$},
xmin=-0.10,xmax=1.14,ymin=-2.50,ymax=0.75,
xtick={0.5,1},xticklabels={},
ytick={-2,-1},
width=0.98\linewidth,height=0.82\linewidth,
tick label style={font=\footnotesize},
label style={font=\small},
legend to name=mireclegend,
legend columns=3,
legend style={font=\fontsize{9}{10.5}\selectfont,draw=none,fill=none,
inner sep=0pt,row sep=-0.5pt,
/tikz/every even column/.append style={column sep=0.4em}},
legend image post style={xscale=0.8},
legend cell align=left,
axis on top=true,
clip=true]
\addplot[name path=milefttop,draw=none,forget plot] coordinates {(0,0.65) (1,0.65)};
\addplot[name path=mileftqone,draw=none,forget plot] coordinates {(0,-2) (0.9,-0.8) (1,0)};
\addplot[draw=none,fill=mirecgreen!20,forget plot] fill between[of=milefttop and mileftqone];
\addplot[name path=mileftqp,draw=none,forget plot] coordinates {(0,-2) (0.75,-1) (1,0)};
\addplot[draw=none,fill=mirecblue!24,forget plot] fill between[of=milefttop and mileftqp];
\addplot[mirecbluedark,line width=1pt,forget plot] coordinates {(0,-2) (0.75,-1) (1,0)};
\addplot[mirecgreendark,line width=1.2pt,dash pattern=on 3pt off 1.8pt,forget plot] coordinates {(0,-2) (0.9,-0.8) (1,0)};
\addplot[mirecorangedark,line width=1.5pt,forget plot] coordinates {(0,-2) (1,0)};
\addplot[only marks,mark=*,mirecbluedark,mark size=1.7pt,forget plot] coordinates {(0.75,-1)};
\addplot[only marks,mark=*,mirecgreendark,mark size=1.7pt,forget plot] coordinates {(0.9,-0.8)};
\addplot[only marks,mark=*,black!85,mark size=2.2pt,forget plot] coordinates {(0,-2) (1,0)};
\node[font=\footnotesize,text=mirecgreendark,anchor=west,inner sep=1.5pt] at (axis cs:0.99,-0.78) {$\underline{Q}^{\,1}$};
\node[font=\footnotesize,text=mirecbluedark,anchor=north west,inner sep=1.5pt] at (axis cs:0.75,-1.10) {$Q_P^{\mathrm{MI}}$};
\node[font=\footnotesize,text=mirecorangedark,anchor=south east,inner sep=1.5pt] at (axis cs:0.35,-1.24) {$Q_X^{\mathrm{MI}}$};
\node[font=\footnotesize,anchor=north east,inner sep=2pt] at (axis cs:0,0) {$0$};
\node[font=\footnotesize,anchor=south,inner sep=2pt] at (axis cs:0.5,0.06) {$\tfrac12$};
\node[font=\footnotesize,anchor=south east,inner sep=2pt] at (axis cs:1,0.06) {$1$};
\addlegendimage{area legend,draw=mirecgreendark,fill=mirecgreen!20,line width=0.6pt}
\addlegendentry{$\operatorname{epi}(\underline Q^{\,1})$}
\addlegendimage{area legend,draw=mirecbluedark,fill=mirecblue!24,line width=0.6pt}
\addlegendentry{$\operatorname{epi}(Q_P^{\mathrm{MI}})$}
\addlegendimage{mirecorangedark,line width=1.5pt}
\addlegendentry{$Q_X^{\mathrm{MI}}$}
\addlegendimage{mirecgreendark,line width=1.2pt,dash pattern=on 3pt off 1.8pt}
\addlegendentry{$\ell^0(x)=8(x-1)$}
\addlegendimage{mirecbluedark,line width=1.1pt,dash pattern=on 4pt off 1.5pt on 0.6pt off 1.5pt}
\addlegendentry{$\ell_P(x)=4(x-1)$}
\addlegendimage{mirecorangedark,line width=1.5pt}
\addlegendentry{$\widetilde\ell(x)=2(x-1)$}
\end{axis}
\end{tikzpicture}
\end{minipage}%
}
\hfill
\subfloat[Best tight cuts evaluated at $\hat{x}=\tfrac12$]{%
\label{subfig:mixed-integer-hamming}%
\begin{minipage}[b]{0.48\textwidth}
\centering
\begin{tikzpicture}
\begin{axis}[
axis lines=middle,
axis line style={black!75,line width=0.6pt},
xlabel={$x$},ylabel={$\eta$},
xmin=-0.10,xmax=1.14,ymin=-2.50,ymax=0.75,
xtick={0.5,1},xticklabels={},
ytick={-2,-1},
width=0.98\linewidth,height=0.82\linewidth,
tick label style={font=\footnotesize},
label style={font=\small},
axis on top=true,
clip=true]
\addplot[name path=mirighttop,draw=none,forget plot] coordinates {(0,0.65) (1,0.65)};
\addplot[name path=mirightqone,draw=none,forget plot] coordinates {(0,-2) (0.9,-0.8) (1,0)};
\addplot[draw=none,fill=mirecgreen!20,forget plot] fill between[of=mirighttop and mirightqone];
\addplot[name path=mirightqp,draw=none,forget plot] coordinates {(0,-2) (0.75,-1) (1,0)};
\addplot[draw=none,fill=mirecblue!24,forget plot] fill between[of=mirighttop and mirightqp];
\addplot[mirecgreendark,line width=0.65pt,forget plot] coordinates {(0,-2) (0.9,-0.8) (1,0)};
\addplot[mirecbluedark,line width=0.65pt,forget plot] coordinates {(0,-2) (0.75,-1) (1,0)};
\addplot[black!50,densely dotted,line width=0.6pt,forget plot] coordinates {(0.5,0) (0.5,-1)};
\addplot[mirecgreendark,line width=1.2pt,dash pattern=on 3pt off 1.8pt,forget plot] coordinates {(0.695,-2.44) (1,0)};
\addplot[mirecbluedark,line width=1.1pt,dash pattern=on 4pt off 1.5pt on 0.6pt off 1.5pt,forget plot] coordinates {(0.39,-2.44) (1,0)};
\addplot[mirecorangedark,line width=1.5pt,forget plot] coordinates {(0,-2) (1,0)};
\draw[mirecgreendark,line width=1.2pt,-{Stealth[length=3.5pt,width=3pt]}] (axis cs:0.715,-2.28)--(axis cs:0.695,-2.44);
\draw[mirecbluedark,line width=1.1pt,-{Stealth[length=3.5pt,width=3pt]}] (axis cs:0.43,-2.28)--(axis cs:0.39,-2.44);
\node[font=\footnotesize,text=mirecgreendark,anchor=west,inner sep=2pt] at (axis cs:0.79,-1.95) {$\ell^0$};
\node[font=\footnotesize,text=mirecbluedark,anchor=east,inner sep=2pt] at (axis cs:0.45,-2.20) {$\ell_P$};
\node[font=\footnotesize,text=mirecorangedark,anchor=south,inner sep=1.5pt] at (axis cs:0.25,-1.42) {$\widetilde\ell$};
\coordinate (mirecpivot) at (axis cs:1,0);
\coordinate (mirecsteep) at (axis cs:0.75,-2);
\coordinate (mirecflat) at (axis cs:0.5,-1);
\draw[fig rotation]
let \p1=($(mirecsteep)-(mirecpivot)$),
    \p2=($(mirecflat)-(mirecpivot)$),
    \n1={atan2(\y1,\x1)},\n2={atan2(\y2,\x2)}
in ($(mirecpivot)+(\n1:1.35cm)$)
arc[start angle=\n1,end angle=\n2,radius=1.35cm];
\addplot[only marks,mark=*,mirecorangedark,mark size=1.9pt,forget plot] coordinates {(0.5,-1)};
\addplot[only marks,mark=*,black!85,mark size=2.2pt,forget plot] coordinates {(0,-2) (1,0)};
\draw[black!85,line width=0.7pt] (axis cs:1,0) circle[radius=4.2pt];
\node[font=\footnotesize,anchor=north east,inner sep=2pt] at (axis cs:0,0) {$0$};
\node[font=\footnotesize,anchor=south,inner sep=2pt] at (axis cs:0.5,0.06) {$\hat{x}=\tfrac12$};
\node[font=\footnotesize,anchor=south east,inner sep=2pt] at (axis cs:1,0.06) {$\bar{x}=1$};
\end{axis}
\end{tikzpicture}
\end{minipage}%
}
\vspace{-.5cm}
\end{figure}

\section{Computational Experiments}\label{sec:computational-experiments}

The computational study addresses four questions. First, does the Hamming disjunction allow slopes that give stronger cuts? Second, do the resulting Hamming cuts improve the approximation of the value function and accelerate convergence? Third, do the gains from evaluating Hamming neighborhoods justify the cost of additional subproblem evaluations? Finally, do these improvements hold in both two-stage problems and multistage problems? We investigate these questions using the stochastic server location problem (SSLP) and the generation expansion problem (GEP), whose mixed-integer subproblems provide challenging settings for evaluating the effectiveness of the proposed cuts. For both SSLP and GEP, we construct the strengthened LP relaxation $\mathcal R^d$ described in Section~\ref{sec:mixed-integer-recourse} using the multi-term disjunctive cuts. At outer iteration $k$, we perform at most $\min\{k,10\}$ rounds of cut generation for each scenario subproblem. We stop earlier if the LP solution satisfies the integrality restrictions or no violated inequality is found. BC and H-SSP$_r$ use the same procedure to strengthen the LP relaxation. The detailed problem formulations and data-generation procedures are provided in Appendix~\ref{app:computational-details}.

We compare ordinary Benders cuts (BC), H-SSP$_r$ cuts with $r\in\{0,1,2\}$, and Lagrangian cuts (LC). H-SSP$_0$ denotes the basic Hamming method that solves~\eqref{obj:binary-hamming-slope-selection}, and H-SSP$_r$ with $r\in\{1,2\}$ solves~\eqref{obj:binary-hamming-neighborhood-selection}, in which we use the reference point $\hat{\xx}=\tfrac12\vec{1}$. We generate Lagrangian cuts by dualizing $\zz=\xx$. We initialize the Lagrangian multipliers with the optimal dual multipliers of these constraints in the LP relaxation and update them using Kelley's cutting-plane method. We measure the optimality gap as $(UB-LB)/|LB| \times 100\%$, where $UB$ and $LB$ denote the upper and lower bounds, respectively. We use a time limit of 3600 seconds and a target optimality gap of 1\%. We report the optimality gap (Gap), the number of outer iterations (Iter.), and the elapsed time in seconds (Time). A dash ``--'' in the Time column indicates that the method did not reach the target gap within the time limit. Iteration time includes the forward pass, cut generation, the master problem update, and policy evaluation during training.

\subsection{Stochastic Server Location Problem}\label{sec:experiments-sslp}
The SSLP benchmark combines binary server-installation decisions with integer assignment decisions in subproblems. Ten test instances combine five choices of $(|J|,|I|)$, the numbers of candidate server locations and client locations, with 100 and 200 equiprobable scenarios.

\paragraph{Comparison with Benchmark Cuts.}
In Table~\ref{tab:sslp-main-results}, all three Hamming methods reach the 1\% target on all 10 instances, compared with 6 each for BC and LC. LC is fastest on the two smallest instances. On the 4 instances with $|J|=15$, BC and LC complete thousands of iterations, but the optimality gap is much higher than the target.

\begin{table}[htbp]
\centering
\caption{Performance of five cut-generation methods on SSLP.}
\label{tab:sslp-main-results}
\makebox[\textwidth][c]{\rotatebox{0}{%
\begin{minipage}{\textwidth}
\centering
\tiny
\renewcommand{\arraystretch}{1.2}
\setlength{\tabcolsep}{1.5pt}
\resizebox{\linewidth}{!}{%
\begin{tabular}{ccc|ccc|ccc|ccc|ccc|ccc}
\toprule[1pt]\midrule
\multicolumn{3}{c|}{}
& \multicolumn{3}{c|}{\textbf{BC}}
& \multicolumn{3}{c|}{\textbf{LC}}
& \multicolumn{3}{c|}{\textbf{H-SSP$_0$}}
& \multicolumn{3}{c|}{\textbf{H-SSP$_1$}}
& \multicolumn{3}{c}{\textbf{H-SSP$_2$}} \\
\cmidrule{1-3}\cmidrule{4-6}\cmidrule{7-9}\cmidrule{10-12}\cmidrule{13-15}\cmidrule{16-18}
$|J|$ & $|I|$ & $|\Omega|$
& Gap [\%] & Iter. & Time [s]
& Gap [\%] & Iter. & Time [s]
& Gap [\%] & Iter. & Time [s]
& Gap [\%] & Iter. & Time [s]
& Gap [\%] & Iter. & Time [s] \\
\cmidrule{1-18}
 5 & 15 & 100 & 0.00 & 16 & 6.9 & 0.00 & 16 & 0.8 & 0.01 & 11 & 3.8 & 0.01 & 10 & 4.5 & 0.21 & 9 & 4.8 \\
 5 & 15 & 200 & 0.00 & 16 & 13.0 & 0.00 & 16 & 1.4 & 0.00 & 11 & 7.5 & 0.65 & 9 & 7.9 & 0.00 & 9 & 7.7 \\
10 & 20 & 100 & 0.00 & 638 & 140.7 & 0.00 & 638 & 55.0 & 0.77 & 197 & 55.1 & 0.99 & 199 & 66.4 & 0.77 & 165 & 92.8 \\
10 & 20 & 200 & 0.00 & 638 & 260.3 & 0.00 & 638 & 96.0 & 0.80 & 195 & 91.3 & 0.80 & 193 & 118.1 & 0.80 & 164 & 197.8 \\
10 & 35 & 100 & 0.00 & 638 & 244.3 & 0.00 & 638 & 70.4 & 0.31 & 244 & 82.5 & 0.31 & 244 & 99.4 & 0.31 & 242 & 220.5 \\
10 & 35 & 200 & 0.00 & 638 & 418.7 & 0.00 & 638 & 124.9 & 0.31 & 242 & 121.3 & 0.31 & 246 & 196.6 & 0.31 & 241 & 398.9 \\
15 & 25 & 100 & 69.17 & 4025 & -- & 69.07 & 4657 & -- & 0.99 & 632 & 394.6 & 1.00 & 638 & 479.1 & 1.00 & 589 & 969.2 \\
15 & 25 & 200 & 69.28 & 3417 & -- & 69.13 & 4410 & -- & 1.00 & 625 & 576.2 & 1.00 & 634 & 728.8 & 0.99 & 606 & 1877.3 \\
15 & 30 & 100 & 62.44 & 4082 & -- & 62.41 & 4267 & -- & 1.00 & 980 & 1030.7 & 0.99 & 906 & 1006.0 & 0.99 & 919 & 1969.9 \\
15 & 30 & 200 & 62.74 & 3622 & -- & 62.73 & 3687 & -- & 1.00 & 949 & 1332.2 & 1.00 & 950 & 1567.8 & 1.00 & 891 & 3032.3 \\
\midrule\bottomrule[1pt]
\end{tabular}}
\end{minipage}}}
\vspace{-3mm}
\end{table}

\begin{figure}[htbp]
\vspace{-2mm}
\centering
\caption{Lower-bound trajectories for SSLP instances $(|J|,|I|,|\Omega|)=(10,35,100)$ (left) and $(15,30,100)$ (right).}\label{fig:sslp-four-method-trajectories}
\includegraphics[width=0.98\linewidth]{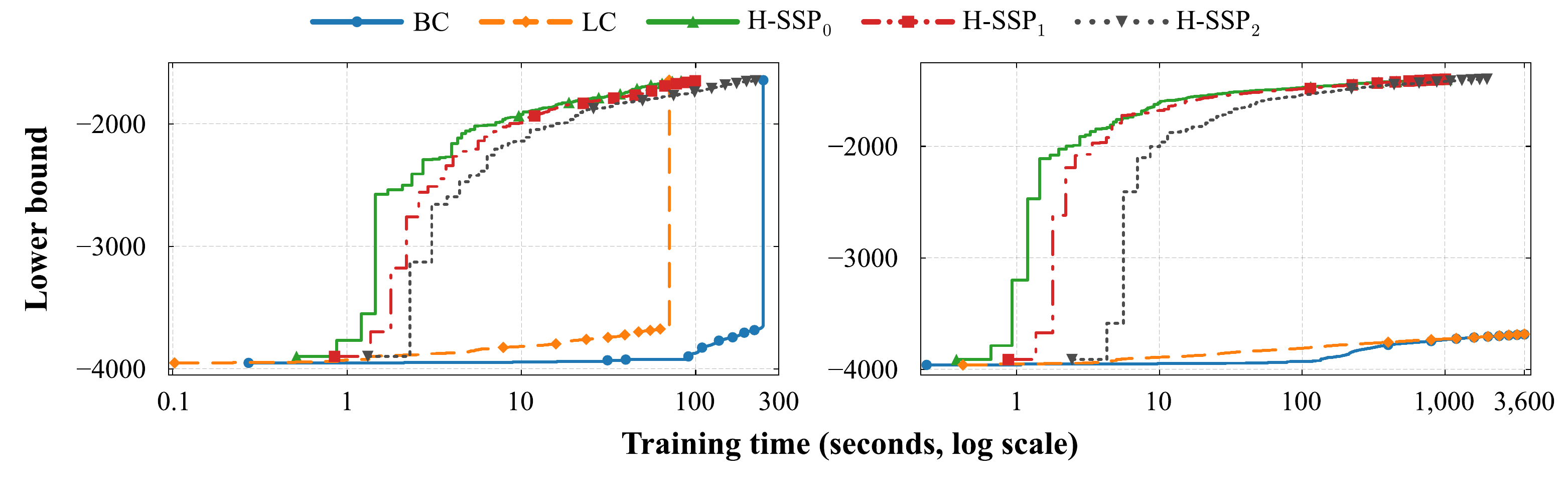}
\vspace{-3mm}
\end{figure}

Figure~\ref{fig:sslp-four-method-trajectories} compares the lower-bound trajectories on two SSLP instances. On the instance with $|J|=10$, BC and LC make slow initial progress, followed by a sharp increase near termination. The Hamming methods improve the lower bound much earlier. On the larger instance, the Hamming methods reach the target while the bounds from BC and LC remain close to their initial values throughout the hour.

\begin{figure}[htbp]
\vspace{-2mm}
\centering
\caption{Iteration times and solution progress on SSLP.}\label{fig:sslp-iteration-time-profile}
\includegraphics[width=0.98\linewidth]{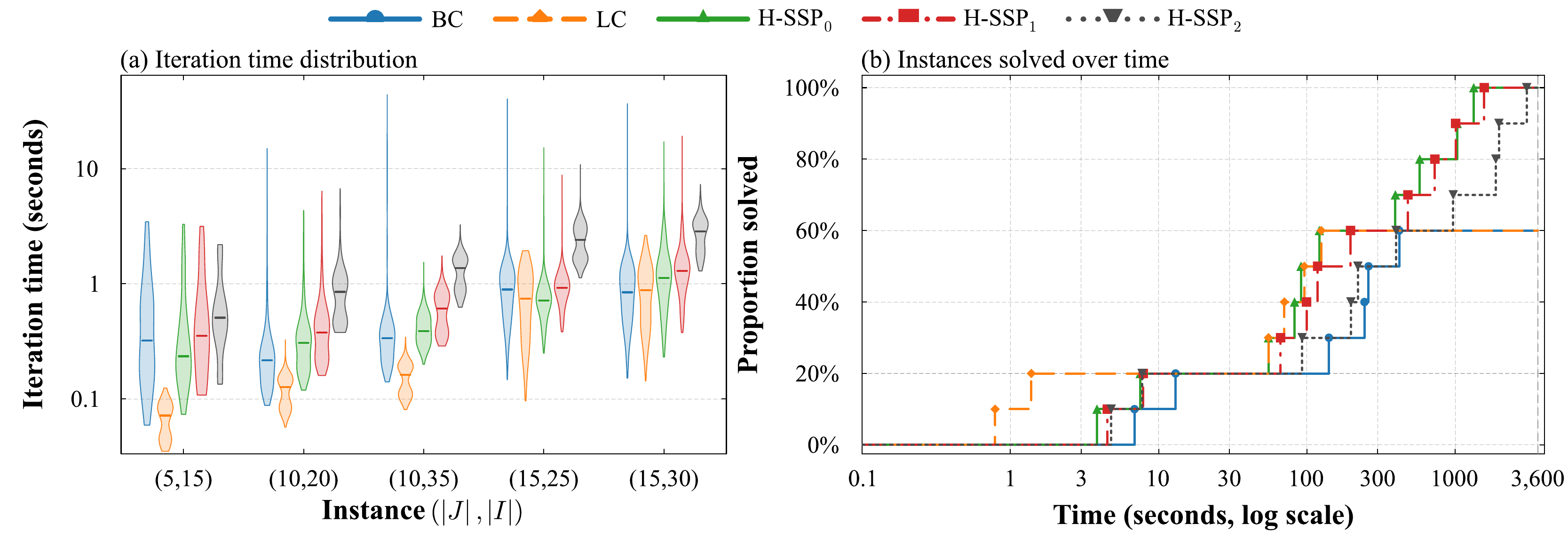}
\vspace{-3mm}
\end{figure}

\paragraph{Effect of Hamming Neighborhoods.}
On SSLP, increasing the radius from 0 to 2 reduces the number of iterations but increases the solution time. H-SSP$_2$ requires fewer iterations than H-SSP$_0$ on every instance, 6.1\% fewer in total, but takes longer on all 10, and its total time is 2.4 times that of H-SSP$_0$. H-SSP$_0$ is fastest among the Hamming methods on 9 of 10 instances, and H-SSP$_1$ is slightly faster on instance $(15,30,100)$. Figure~\ref{fig:sslp-iteration-time-profile} shows that H-SSP$_2$ has a longer median iteration time than H-SSP$_0$, which outweighs the reduction in the number of iterations.

\subsection{Generation Expansion Problem}\label{sec:experiments-gep}
Each candidate generation unit has a binary state indicating whether it has been built, and future demand and gas prices are uncertain. We test catalogs of $15$ and $36$ units with $5$ and $10$ stages, and a $74$-unit catalog with $10$ stages. At each iteration, we compute the mean cost of the sampled $100$ forward paths as the statistical upper bound. Due to sampling variability, this estimate may fall below the lower bound, resulting in a negative gap. We report the resulting negative gaps without truncation. The statistical gap serves as a stopping criterion and does not certify optimality.

\paragraph{Comparison with Benchmark Cuts.}
Table~\ref{tab:gep-main-results} shows that LC is fastest on the smallest instance but reaches the time limit on the other four. Each Hamming method reaches the $1\%$ target gap on 4 of the 5 instances, including $(74,10)$, where LC completes no outer iteration.

\begin{table}[htbp]
\centering
\caption{Performance of five cut-generation methods on GEP.}
\label{tab:gep-main-results}
\makebox[\textwidth][c]{\rotatebox{0}{%
\begin{minipage}{\textwidth}
\centering
\tiny
\renewcommand{\arraystretch}{1.2}
\setlength{\tabcolsep}{1.5pt}
\resizebox{\linewidth}{!}{%
\begin{tabular}{cc|ccc|ccc|ccc|ccc|ccc}
\toprule[1pt]\midrule
\multicolumn{2}{c|}{}
& \multicolumn{3}{c|}{\textbf{BC}}
& \multicolumn{3}{c|}{\textbf{LC}}
& \multicolumn{3}{c|}{\textbf{H-SSP$_0$}}
& \multicolumn{3}{c|}{\textbf{H-SSP$_1$}}
& \multicolumn{3}{c}{\textbf{H-SSP$_2$}} \\
\cmidrule{1-2}\cmidrule{3-5}\cmidrule{6-8}\cmidrule{9-11}\cmidrule{12-14}\cmidrule{15-17}
$|G|$ & $T$
& Gap [\%] & Iter. & Time [s]
& Gap [\%] & Iter. & Time [s]
& Gap [\%] & Iter. & Time [s]
& Gap [\%] & Iter. & Time [s]
& Gap [\%] & Iter. & Time [s] \\
\cmidrule{1-17}
15 & 5 & 15.81 & 734 & -- & 1.00 & 676 & 1681.3 & -1.01 & 637 & 2988.8 & -3.56 & 637 & 2273.5 & -5.47 & 637 & 2220.1 \\
15 & 10 & 43.32 & 617 & -- & 9.78 & 1143 & -- & 6.44 & 494 & -- & 4.79 & 499 & -- & 3.14 & 526 & -- \\
36 & 5 & 76.07 & 29 & -- & 74.33 & 23 & -- & 0.66 & 123 & 1396.9 & 0.93 & 112 & 886.6 & 0.62 & 123 & 1341.7 \\
36 & 10 & 59.07 & 220 & -- & 56.70 & 248 & -- & 0.29 & 81 & 1404.7 & 0.90 & 81 & 1103.8 & 0.29 & 81 & 1278.6 \\
74 & 10 & 64.23 & 16 & -- & -- & 0 & -- & 0.85 & 15 & 884.4 & 0.99 & 19 & 1307.8 & -0.14 & 20 & 1899.9 \\
\midrule\bottomrule[1pt]
\end{tabular}}
\end{minipage}}}
\par\footnotesize\smallskip
\vspace{-3mm}
\end{table}

\begin{figure}[htbp]
\vspace{-2mm}
\centering
\caption{Lower-bound trajectories for GEP instances $(|G|,T)=(36,5)$ (left) and $(36,10)$ (right).}\label{fig:gep-four-method-trajectories}
\includegraphics[width=0.98\linewidth]{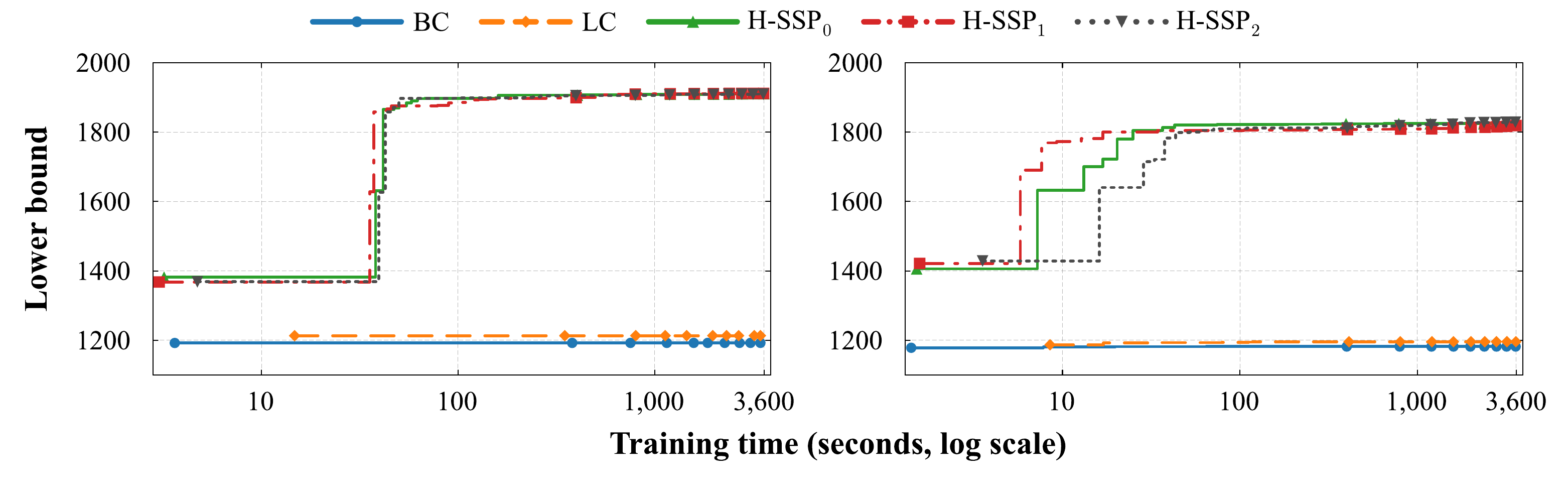}
\vspace{-3mm}
\end{figure}

Figure~\ref{fig:gep-four-method-trajectories} compares the lower-bound trajectories on the two 36-unit instances. The Hamming methods make rapid progress and finish with stronger bounds than BC and LC. The relative performance of the Hamming methods changes during training: on the ten-stage instance, H-SSP$_1$ takes an early lead, but H-SSP$_2$ achieves the highest lower bound.

\begin{figure}[htbp]
\vspace{-2mm}
\centering
\caption{Iteration times and solution progress on GEP.}\label{fig:gep-iteration-time-profile}
\includegraphics[width=0.98\linewidth]{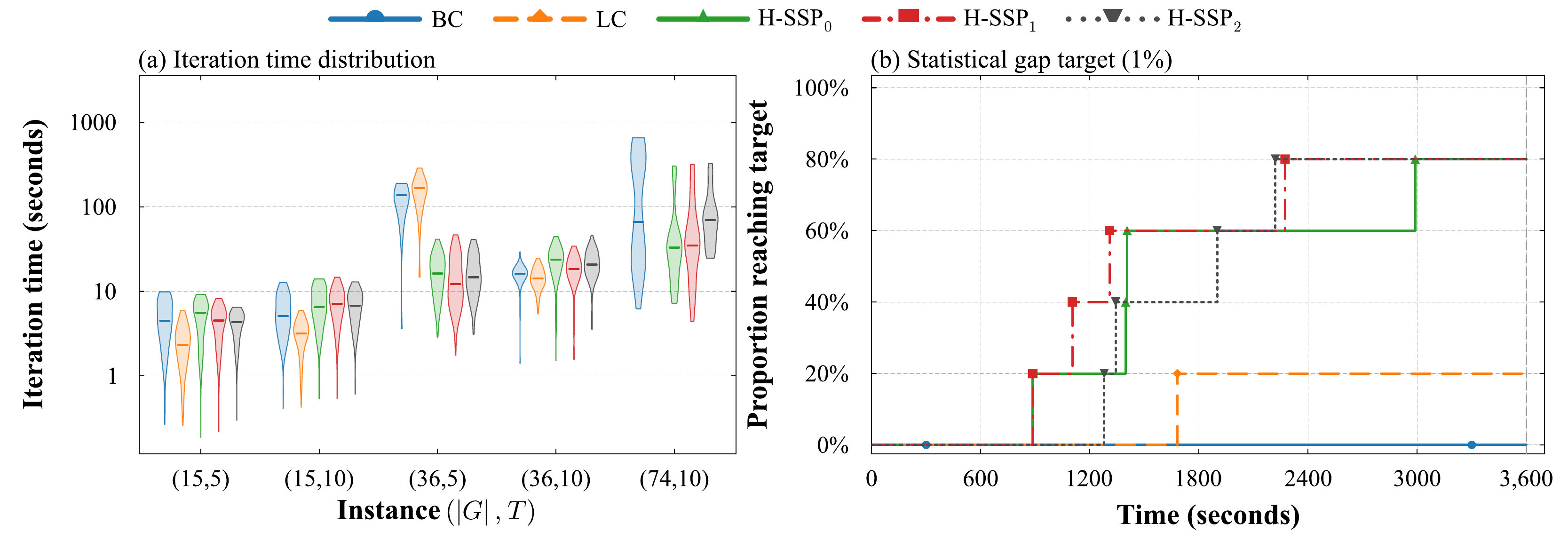}
\vspace{-3mm}
\end{figure}

\paragraph{Effect of Hamming Neighborhoods.}
H-SSP$_1$ and H-SSP$_2$ both reach the target sooner than H-SSP$_0$ on $(15,5)$, $(36,5)$, and $(36,10)$. On $(74,10)$, H-SSP$_0$ reaches the target first. On $(15,10)$, all three methods reach the time limit, and the gap decreases from 6.44\% to 4.79\% and 3.14\% as the radius increases from zero to two. Figure~\ref{fig:gep-iteration-time-profile} shows that H-SSP$_1$ and H-SSP$_2$ each reach the 1\% target on four of the five instances within 2400 seconds, while H-SSP$_0$ requires about 3000 seconds.

\subsection{Cut Strength and the Dominance Requirement}\label{sec:experiments-cut-strength}
The Hamming disjunction can enlarge the set of admissible slopes, but cuts that are tight at $\bar{\xx}$ can give different lower bounds at the next master solution. To understand which design choices in H-SSP$_0$ account for its performance and how our approach improves upon existing ones, in Appendix~\ref{app:dominance-experiments} we compare seven methods that differ in where the cut must be valid, how its slope is selected, and whether it is required to dominate the ordinary Benders cut.

\paragraph{Effect of Cut Selection.}
Both BC and H-BCG maximize the cut value at $\bar{\xx}$ to generate tight cuts. BC uses cuts valid throughout $P$, while H-BCG uses cuts valid on the Hamming disjunction. The two methods reach the 1\% optimality gap on the same six of the ten SSLP instances and on none of the five GEP instances. The Magnanti--Wong (MW) method~\citep{magnanti1981accelerating} and H-PCGP use the Pareto selection objective. Both maximize the value at $\hat{\xx}$ among cuts tight at $\bar{\xx}$, MW over ordinary Benders cuts and H-PCGP over Hamming Benders cuts. MW still reaches the target on six SSLP instances, while H-PCGP reaches it on eight, including two with $|J|=15$. Thus, the additional slopes admitted by the Hamming disjunction are most useful when the reference point guides the choice among them.

Appendix~\ref{app:reference-point-comparison} examines how the dominance constraint affects cut values at the reference point. Although H-SSP$_0$ yields lower cut values than H-PCGP across most comparisons in Table~\ref{tab:scenario-dominance}, it delivers superior overall computational performance. In particular, the H-SSP$_0$ cut improves upon BC at $\hat{\xx}$ in all 300 iterations, while incurring a median loss relative to H-PCGP of just 0.01\% of the H-PCGP gain on SSLP and 0.40\% on GEP. Consequently, H-SSP$_0$ preserves the ordinary bound at every feasible binary master solution with negligible loss at the reference point. This convergence advantage is most pronounced on the four SSLP instances with $|J|=15$, where H-SSP$_0$ reaches the 1\% target in all four cases, compared with only two for H-PCGP.

\section{Conclusions}\label{sec:conclusions}

In this paper, we study integral-valid Benders cuts for problems with binary master decision variables. We show that enforcing cut validity across fractional master solutions can restrict cut slopes and weaken bounds at other binary solutions. By using the Hamming disjunction to exclude fractional points near the current master solution while retaining all feasible binary solutions, we characterize the cuts that are valid on the remaining region and tight at the current solution. We then introduce a cut-selection scheme that guarantees a lower approximation at least as strong as a given ordinary Benders cut at every feasible binary solution. Crucially, this construction can strengthen cuts even when the ordinary Benders slope is unique, while evaluating neighboring binary solutions further enlarges the admissible cut family. Computational experiments confirm the effectiveness of the proposed framework, demonstrating superior overall computational performance compared with existing cut-generation methods.

\section*{AI Declaration}
AI tools were used to assist with manuscript editing and code organization. The authors have reviewed, verified, and appropriately edited the AI-generated content.

\begingroup
\def\UrlBreaks{\do\/}
\def\UrlBigBreaks{}
\let\startreferences\thebibliography
\renewcommand{\thebibliography}[1]{%
  \startreferences{#1}%
  \hyphenpenalty=300
  \rightskip=0pt plus 2em
  \parfillskip=0pt plus .38\linewidth
}
\bibliographystyle{informs2014}
\bibliography{Refs}
\endgroup

\newpage
\ECSwitch
\begin{APPENDICES}

\renewcommand*{\theHsection}{appendix.\arabic{section}}
\renewcommand*{\theHequation}{appendix.\arabic{equation}}
\renewcommand*{\theHtable}{appendix.\arabic{table}}
\renewcommand*{\theHfigure}{appendix.\arabic{figure}}
\renewcommand*{\theHtheorem}{appendix.\arabic{theorem}}
\def\theHproposition{appendix.\arabic{proposition}}
\def\theHcorollary{appendix.\arabic{corollary}}
\def\theHlemma{appendix.\arabic{lemma}}
\def\theHremark{appendix.\arabic{remark}}
\def\theHexample{appendix.\arabic{example}}

\section{Computational Details and Instance Generation}\label{app:computational-details}
\subsection{Experimental Design}\label{sec:experimental-design}
The algorithms are implemented in Julia 1.12.5~\citep{bezanson2017julia} using JuMP 1.20.0~\citep{lubin2023jump} and Gurobi versions 10.0.1~\citep{gurobi2023}. We conducted the experiments on an Apple M3 with 12 hardware threads and 48 GB of memory, using one driver and five worker processes.

\subsection{Stochastic Server Location Problem}\label{app:sslp}
The SSLP is based on the stochastic server location benchmark of~\citet{ntaimo2005million} and the disjunctive decomposition study of~\citet{qi2017ancestral}. Let $I$ denote the set of client locations, $J$ the set of candidate server locations, and $\Omega$ the set of scenarios. The binary variable $x_j$ indicates whether a server is installed at location $j$, and $c_j$ is the installation cost. At most $b$ servers can be installed. In scenario $\omega$, the integer variable $y_{\omega ij}$ is the number of clients from location $i$ assigned to server $j$, and the continuous variable $s_{\omega j}$ measures excess resource use at server $j$. The demand at client location $i$ is $h_{\omega i}$, assigning one client from $i$ to $j$ consumes $d_{ij}$ units of capacity and earns $q_{ij}$ units of revenue, and each unit of excess resource use costs $q_{0j}$. With scenario probability $p_\omega$, the extensive formulation is
\begin{subequations}\label{prob:computational-sslp}
\begin{align}
\min_{\xx,\yy,\vec{s}}\quad
&\sum_{j\in J}c_jx_j
+\sum_{\omega\in\Omega}p_\omega
\left(
\sum_{j\in J}q_{0j}s_{\omega j}
-\sum_{i\in I}\sum_{j\in J}q_{ij}y_{\omega ij}
\right)
\label{obj:computational-sslp}\\
\mathrm{s.t.}\quad
&\sum_{j\in J}x_j\le b
\label{con:computational-sslp-cardinality}\\
&\sum_{i\in I}d_{ij}y_{\omega ij}-s_{\omega j}
\le w x_j
&& \forall j\in J,\ \omega\in\Omega
\label{con:computational-sslp-capacity}\\
&\sum_{j\in J}y_{\omega ij}=h_{\omega i}
&& \forall i\in I,\ \omega\in\Omega
\label{con:computational-sslp-assignment}\\
&x_j\in\{0,1\}
&& \forall j\in J
\label{con:computational-sslp-first-stage}\\
&y_{\omega ij}\in\{0,\ldots,v\}
&& \forall i\in I,\ j\in J,\ \omega\in\Omega
\label{con:computational-sslp-allocation}\\
&s_{\omega j}\ge0
&& \forall j\in J,\ \omega\in\Omega.
\label{con:computational-sslp-shortage}
\end{align}
\end{subequations}
The variables $s_{\omega j}$ make the recourse problem feasible for every value of $\xx$, and the bounded assignment variables make the optimal value finite. Thus, SSLP satisfies Assumption~\ref{assumption:binary-complete-recourse} while allowing mixed-integer recourse.

We generate SSLP data as follows. $c_j$ is sampled uniformly from $[40,80]$, $d_{ij}=q_{ij}$ with $d_{ij}$ sampled uniformly from $[0,25]$, and $q_{0j}=1000$. We set $v=5$ and $b=\lfloor |J|/2\rfloor$. Server capacity is $w=v\sum_{i\in I}\sum_{j\in J}d_{ij}/(2|J|)$. For every $i\in I$ and $\omega\in\Omega$, demand $h_{\omega i}$ is sampled from a binomial distribution with parameters $v$ and $1/2$. All scenarios have the same probability. The tested profiles are $(|J|,|I|)\in\{(5,15),(10,20),(10,35),(15,25),(15,30)\}$ and $|\Omega|\in\{100,200\}$.

Although the SSLP master problem allows at most $\lfloor |J|/2\rfloor$ locations to open, Rather than using the master feasible set $X$ in the cut generation problem, we exploit the fact that all master variables are binary and restrict copies of the opening variables only to the box $X_{\mathrm{box}} = \{0,1\}^{|J|}$ in each scenario subproblem, omitting constraint~\eqref{con:computational-sslp-cardinality}. Applying the Hamming disjunction over $X_{\mathrm{box}}$ still yields cuts valid at every feasible master solution, while ensuring that the reference point $\hat{\xx}=\tfrac12\vec{1}$ lies in the interior of $X_{\mathrm{box}}$. Thus, Proposition~\ref{prop:binary-hamming-pareto-selection} applies with $X_{\mathrm{box}}$ in place of $X$.

\subsection{Generation Expansion Problem}\label{app:gep}

The GEP is a multistage stochastic capacity-planning model with individual binary investment decisions. Let $\mathcal{T}=\{1,\ldots,T\}$ be the stages, $G$ the candidate generation units, and $B$ the three load blocks. The binary state $x_{tg}$ indicates whether unit $g$ has been commissioned by the end of stage $t$, and $w_{tg}=x_{tg}-x_{t-1,g}$ is the build increment, with $x_{0g}=0$ for $g\in G$. For realization $\xi_t$, variable $y_{tbg}$ is the energy generated by unit $g$ in block $b$, and $s_{tb}$ is the unmet load. Let $\kappa_{tg}$ be the discounted investment cost, $\gamma_{tbg}(\xi_t)$ the discounted generation cost, $\pi_t$ the discounted unmet-load penalty, $H_b$ the hours represented by block $b$, $\bar p_g$ the nameplate output, $a_{gb}$ the block availability factor, and $d_{tb}(\xi_t)$ the block demand. The multistage formulation is
\begin{subequations}\label{prob:computational-gep}
\begin{align}
\min_{\xx,\ww,\yy,\vec{s}}\quad
&\mathbb{E}\left[
\sum_{t\in\mathcal{T}}
\left(
\sum_{g\in G}\kappa_{tg}w_{tg}
+\sum_{b\in B}\sum_{g\in G}\gamma_{tbg}(\xi_t)y_{tbg}
+\pi_t\sum_{b\in B}s_{tb}
\right)
\right]
\label{obj:computational-gep}\\
\text{s.t.}\quad
&x_{tg}=x_{t-1,g}+w_{tg}
&&\forall t\in\mathcal{T},\;g\in G
\label{con:computational-gep-transition}\\
&y_{tbg}\le H_b\bar p_ga_{gb}x_{tg}
&&\forall t\in\mathcal{T},\;b\in B,\;g\in G
\label{con:computational-gep-capacity}\\
&\sum_{g\in G}y_{tbg}+s_{tb}=d_{tb}(\xi_t)
&&\forall t\in\mathcal{T},\;b\in B
\label{con:computational-gep-demand}\\
&x_{tg}\in\{0,1\},\quad w_{tg}\ge0
&&\forall t\in\mathcal{T},\;g\in G
\label{con:computational-gep-investment}\\
&y_{tbg}\ge0
&&\forall t\in\mathcal{T},\;b\in B,\;g\in G
\label{con:computational-gep-operation}\\
&s_{tb}\ge0
&&\forall t\in\mathcal{T},\;b\in B.
\end{align}
\end{subequations}
Decisions are adapted to the information available at their stage. Unmet load makes every stage problem feasible, and the finite demand bounds make the optimal value finite.

The candidate catalog contains coal, combined-cycle, combustion-turbine, nuclear, wind, and integrated-gasification combined-cycle units. The 15-, 36-, and 74-unit profiles use, respectively, technology counts $(1,2,2,1,8,1)$, $(2,5,5,1,21,2)$, and $(4,10,10,1,45,4)$. The smaller catalogs are fixed subsets of the largest one. Deterministic unit-level perturbations generate heterogeneous capital cost, heat rate, operating cost, and block availability. We use three annual load blocks with shares $(0.50,0.40,0.10)$ and multipliers $(0.88,1.05,1.40)$. Mean demand at stage $t$, before the block adjustments, equals reference demand times $(1.05^t-1)$. Investment is discounted at 8\%, fuel prices grow by 2\%, and operating costs grow by 3\%. The unmet-load penalty is 100000. The root is deterministic. At every non-root stage, an equiprobable three-point support matches joint demand and gas-price shocks, with volatilities of 0.10 and 0.30 and a correlation of 0.78. Reference demand is calibrated so that the full catalog serves the highest terminal realization at 90\% capacity utilization. We test $|G|\in\{15,36,74\}$ and $T\in\{5,10\}$, with $T=10$ for $|G|=74$, and divide monetary quantities by $10^7$ for numerical scaling.

\section{Effect of Cut Selections}\label{app:dominance-experiments}

We also compare our methods with Magnanti--Wong (MW) cuts, H-BCG, H-PCGP, the combination of H-PCGP and ordinary Benders cuts (H-PCGP + BC), and $\ell_1$-normalized deepest cuts (Deep BC). The method of \citet{magnanti1981accelerating} selects the ordinary Benders cut with the largest value at the reference point $\hat{\xx}$ by solving $\max_{\uu\ge\vzero}\bigl\{\uu^{\top}(\bb-T\hat{\xx})\;\bigm|\allowbreak\;W^{\top}\uu\le\ff,\allowbreak\;{\uu^{\top}(\bb-T\bar{\xx})=Q(\bar{\xx})}\bigr\}$. H-BCG and H-PCGP solve~\eqref{opt:binary-hamming-ordinary-generation} and \eqref{obj:binary-hamming-pareto-selection}, respectively. Deep BC maximizes normalized violation at the current master solution over cuts valid for the strengthened continuous epigraph~\citep{hosseini2024deepest}.

\paragraph{Lower-bound trajectories.}
We compare how quickly the seven methods improve the lower bound on SSLP and GEP when each method selects its own sequence of master solutions. We report the first iteration that meets the 1\% gap target or the last iteration completed within 3600 seconds.

On SSLP, H-SSP$_0$ reaches the target on all ten instances, two H-PCGP variants on eight, and BC, MW, and H-BCG on six each (Tables~\ref{tab:sslp-main-results} and~\ref{tab:hpcgp-sslp-performance}). On all 9 instances where Deep BC reaches the target, H-SSP$_0$ uses fewer outer iterations. H-PCGP + BC reaches the target sooner than H-SSP$_0$ on all six instances with at most ten candidate server locations. On the four instances with $|J|=15$, H-SSP$_0$ is the fastest of the seven methods. For $|I|=25$, H-SSP$_0$ reaches the target in 394.6 and 576.2 seconds with 100 and 200 scenarios, respectively, compared with 1348.7 and 1842.5 seconds for H-PCGP. These times correspond to savings of 70.7\% and 68.7\%, respectively. For $|I|=30$, H-SSP$_0$ reaches the target in 1030.7 seconds with 100 scenarios and 1332.2 seconds with 200 scenarios. H-PCGP reaches the 3600-second time limit on both instances. Across these four $|J|=15$ instances, the final gaps range from 31.29\% to 47.09\% for MW and \mbox{from 62.44\% to 69.28\% for BC.}

\begin{table}[htbp]
\centering
\caption{Performance of cut-selection methods on SSLP.}
\label{tab:hpcgp-sslp-performance}
\makebox[\textwidth][c]{\rotatebox{0}{%
\begin{minipage}{\textwidth}
\centering
\tiny
\renewcommand{\arraystretch}{1.2}
\setlength{\tabcolsep}{1.5pt}
\resizebox{\linewidth}{!}{%
\begin{tabular}{ccc|ccc|ccc|ccc|ccc|ccc}
\toprule[1pt]\midrule
\multicolumn{3}{c|}{}
& \multicolumn{3}{c|}{\textbf{MW}}
& \multicolumn{3}{c|}{\textbf{H-BCG}}
& \multicolumn{3}{c|}{\textbf{H-PCGP}}
& \multicolumn{3}{c|}{\textbf{H-PCGP + BC}}
& \multicolumn{3}{c}{\textbf{Deep BC}} \\
\cmidrule{1-3}\cmidrule{4-6}\cmidrule{7-9}\cmidrule{10-12}\cmidrule{13-15}\cmidrule{16-18}
$|J|$ & $|I|$ & $|\Omega|$
& Gap [\%] & Iter. & Time [s]
& Gap [\%] & Iter. & Time [s]
& Gap [\%] & Iter. & Time [s]
& Gap [\%] & Iter. & Time [s]
& Gap [\%] & Iter. & Time [s] \\
\cmidrule{1-18}
5 & 15 & 100 & 0.00 & 16 & 7.4 & 0.01 & 16 & 9.4 & 0.52 & 10 & 3.2 & 0.52 & 10 & 3.4 & 0.99 & 17 & 12.8 \\
5 & 15 & 200 & 0.00 & 16 & 13.5 & 0.00 & 16 & 15.2 & 0.00 & 10 & 6.6 & 0.00 & 10 & 6.6 & 0.77 & 17 & 22.3 \\
10 & 20 & 100 & 0.77 & 207 & 74.1 & 0.00 & 632 & 146.5 & 0.91 & 240 & 61.2 & 0.77 & 188 & 38.7 & 1.00 & 282 & 74.8 \\
10 & 20 & 200 & 0.80 & 205 & 127.4 & 0.00 & 632 & 241.9 & 0.98 & 244 & 105.0 & 0.80 & 185 & 74.1 & 0.98 & 295 & 149.4 \\
10 & 35 & 100 & 0.31 & 262 & 138.2 & 0.90 & 637 & 230.0 & 0.99 & 334 & 108.3 & 0.99 & 230 & 60.7 & 0.97 & 342 & 232.0 \\
10 & 35 & 200 & 0.31 & 250 & 201.0 & 0.00 & 638 & 390.1 & 0.98 & 329 & 152.1 & 0.97 & 230 & 101.4 & 22.88 & 110 & -- \\
15 & 25 & 100 & 47.09 & 3673 & -- & 69.30 & 3114 & -- & 0.99 & 1366 & 1348.7 & 1.00 & 1052 & 1496.4 & 1.00 & 1130 & 597.8 \\
15 & 25 & 200 & 47.09 & 3130 & -- & 69.33 & 3033 & -- & 1.00 & 1404 & 1842.5 & 0.99 & 1088 & 1938.2 & 0.99 & 1151 & 891.2 \\
15 & 30 & 100 & 31.31 & 2992 & -- & 31.76 & 2356 & -- & 1.76 & 1833 & -- & 1.25 & 1398 & -- & 1.00 & 1808 & 1468.9 \\
15 & 30 & 200 & 31.29 & 2363 & -- & 31.72 & 2267 & -- & 2.12 & 1689 & -- & 1.45 & 1359 & -- & 1.00 & 1800 & 1858.9 \\
\midrule\bottomrule[1pt]
\end{tabular}}
\end{minipage}}}
\end{table}

On both SSLP instances in Figure~\ref{fig:hpcgp-sslp-1}, the two H-PCGP variants improve the lower bound earlier than H-SSP$_0$. Deep BC gives the highest initial bound, but H-SSP$_0$ gives the tightest bounds at 100 seconds. BC and MW improve the lower bound slowly over this interval.

\begin{figure}[htbp]
\vspace{-2mm}
\centering
\caption{Lower-bound trajectories during the first 100 seconds on SSLP instances $(|J|,|I|,|\Omega|)=(15,25,200)$ and $(15,30,200)$.}\label{fig:hpcgp-sslp-1}
\includegraphics[width=0.98\linewidth]{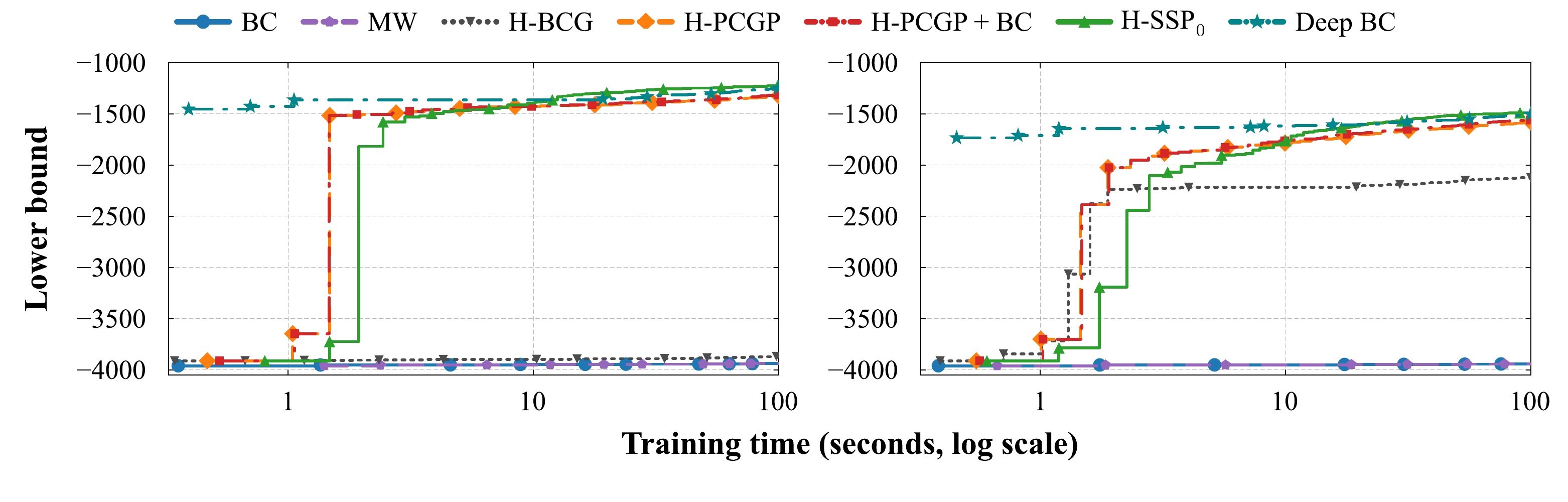}
\vspace{-3mm}
\end{figure}

On GEP, H-SSP$_0$ and both H-PCGP variants reach the 1\% statistical gap target on the same four of the five instances (Tables~\ref{tab:gep-main-results} and~\ref{tab:hpcgp-gep-performance}), while MW reaches the target on two of the five instances. The exception is $(|G|,T)=(15,10)$, where H-SSP$_0$ gives the smallest final estimated gap among the seven methods compared here (6.44\%). BC, H-BCG, and Deep BC finish above the target on all five instances. H-SSP$_0$ achieves smaller optimality gaps than BC and Deep BC on every instance. Table~\ref{tab:gep-main-results} reports the performance for H-SSP$_0$. Among the seven methods, H-PCGP reaches the target first on $(15,5)$ and H-PCGP + BC on $(36,5)$. H-SSP$_0$ reaches the target first on $(36,10)$ and $(74,10)$, in 1404.7 and 884.4 seconds, respectively.

\begin{table}[htbp]
\centering
\caption{Performance of cut-selection methods on GEP.}
\label{tab:hpcgp-gep-performance}
\makebox[\textwidth][c]{\rotatebox{0}{%
\begin{minipage}{\textwidth}
\centering
\tiny
\renewcommand{\arraystretch}{1.2}
\setlength{\tabcolsep}{1.5pt}
\resizebox{\linewidth}{!}{%
\begin{tabular}{cc|ccc|ccc|ccc|ccc|ccc}
\toprule[1pt]\midrule
\multicolumn{2}{c|}{}
& \multicolumn{3}{c|}{\textbf{MW}}
& \multicolumn{3}{c|}{\textbf{H-BCG}}
& \multicolumn{3}{c|}{\textbf{H-PCGP}}
& \multicolumn{3}{c|}{\textbf{H-PCGP + BC}}
& \multicolumn{3}{c}{\textbf{Deep BC}} \\
\cmidrule{1-2}\cmidrule{3-5}\cmidrule{6-8}\cmidrule{9-11}\cmidrule{12-14}\cmidrule{15-17}
$|G|$ & $T$
& Gap [\%] & Iter. & Time [s]
& Gap [\%] & Iter. & Time [s]
& Gap [\%] & Iter. & Time [s]
& Gap [\%] & Iter. & Time [s]
& Gap [\%] & Iter. & Time [s] \\
\cmidrule{1-17}
15 & 5 & -0.34 & 637 & 2553.3 & 242.67 & 803 & -- & -3.42 & 637 & 2213.0 & -4.50 & 637 & 3121.1 & 7.47 & 773 & -- \\
15 & 10 & 10.17 & 555 & -- & 529.34 & 568 & -- & 8.80 & 507 & -- & 6.87 & 429 & -- & 26.96 & 612 & -- \\
36 & 5 & 1.00 & 147 & 1419.4 & 623.35 & 298 & -- & 0.99 & 145 & 1558.6 & 0.40 & 65 & 1291.3 & 41.82 & 126 & -- \\
36 & 10 & 24.94 & 181 & -- & 1393.07 & 208 & -- & -0.51 & 141 & 2375.2 & -0.16 & 81 & 1636.3 & 64.23 & 212 & -- \\
74 & 10 & 26.34 & 39 & -- & 2090.08 & 33 & -- & 0.05 & 25 & 1784.5 & 0.87 & 15 & 1988.5 & 60.24 & 4 & -- \\
\midrule\bottomrule[1pt]
\end{tabular}}
\end{minipage}}}
\end{table}

H-BCG maximizes the cut value at the current master solution $\bar{\xx}$, so every Hamming-valid cut tight at $\bar{\xx}$ is optimal. Problem~\eqref{opt:binary-hamming-ordinary-generation} includes the auxiliary multipliers $\widetilde{\uu}$, $\widetilde{\vec\gamma}$, and $\widetilde{\lambda}$ from~\eqref{eq:binary-hamming-valid-coefficient-set}. An optimal extreme point in this extended space can project to a non-extreme point in the space of cut coefficients $(\widetilde v,\widetilde{\vec\mu})$. Among the optimal solutions, the solver may return a cut whose value drops sharply when the master solution changes.

\section{Cut Strength at the Reference Point}\label{app:reference-point-comparison}

In this section, we explore two questions: how much a Hamming cut improves on the ordinary Benders cut, and how much of that improvement is lost when we impose dominance.

To compare cuts generated at the same binary master solution $\bar{\xx}$, we run 20 iterations on each of the ten SSLP and five GEP instances. Write $\ell^0$, $\ell$, and $\widetilde\ell$ for the ordinary Benders, H-PCGP, and H-SSP$_0$ cuts, respectively. All three have the same value at $\bar{\xx}$. At the reference point $\hat{\xx}=\tfrac12\vec{1}$, their values satisfy $\ell^0(\hat{\xx})\le\widetilde\ell(\hat{\xx})\le\ell(\hat{\xx})$. The first inequality follows from dominance over BC. The second holds because H-PCGP maximizes the cut value at $\hat{\xx}$ over the same family of tight Hamming-valid cuts without the dominance constraints.

\paragraph{Improvement over the ordinary Benders cut.}
Figure~\ref{fig:raw-reference-gains} shows the gain $\widetilde\ell(\hat{\xx})-\ell^0(\hat{\xx})$ in the units of each problem's objective. The gain was positive in all 200 SSLP and all 100 GEP iterations. For example, the GEP bar over $[125,150)$ counts the 37 iterations in which H-SSP$_0$ raised the cut value by at least 125 and less than 150.

\begin{figure}[htbp]
\centering
\caption{Distribution of increase in cut value at $\hat{\xx}$ from BC to H-SSP$_0$.}\label{fig:raw-reference-gains}
\includegraphics[width=0.98\linewidth]{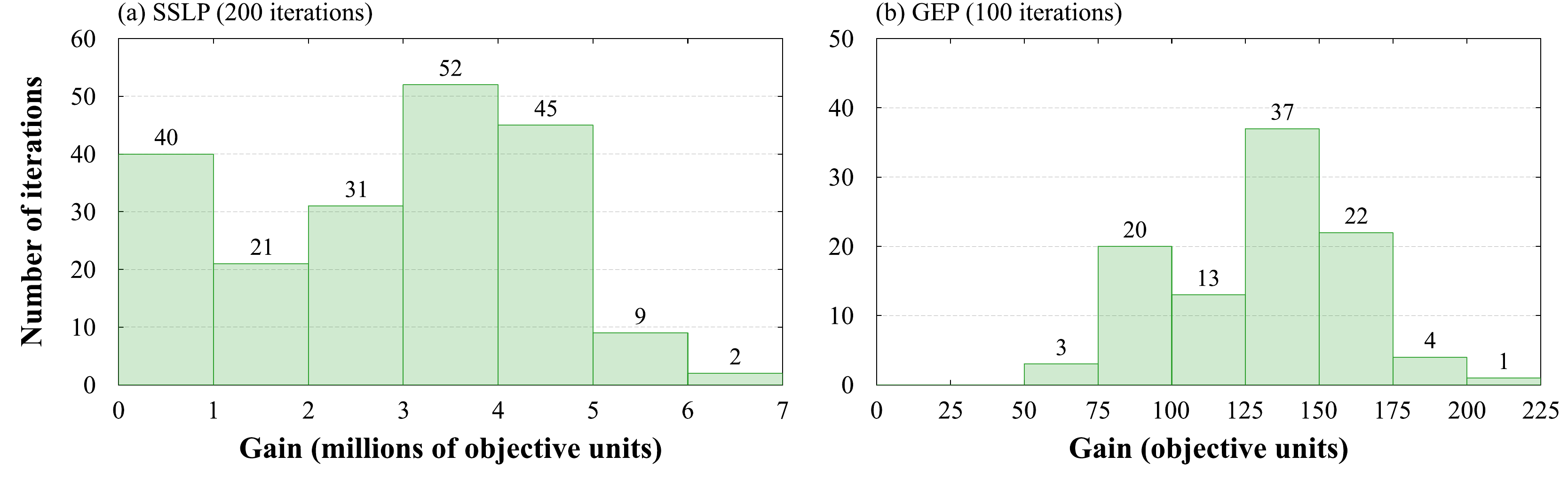}
\end{figure}

\paragraph{Changes in the cut slopes.}\label{app:reference}
In SSLP, the coefficient of $x_j$ gives the change in the cut value when a closed location $j$ is opened and all other decisions are held fixed. For BC, this coefficient was $-wq_{0j}$, so the bound fell by the server capacity $w$ times the excess-use penalty $q_{0j}$. Since the cuts agree at $\bar{\xx}$, the larger H-SSP$_0$ coefficient at each closed location gave a higher bound after that location was opened. Counting each location once per iteration in which it was closed gave 1443 pairs of coefficients over the 200 SSLP iterations. The median was $-791283$ for BC and $-306$ for H-SSP$_0$. The H-SSP$_0$ slope had a smaller Euclidean norm in every SSLP iteration.

On GEP, H-SSP$_0$ gave a higher bound at $\hat{\xx}$ in every iteration, including those in which its slope had a larger Euclidean norm than the BC slope. The median ratio $\norm{\widetilde{\vec\mu}}_2/\norm{\vec\mu^0}_2$ was $1.04$.

\paragraph{Cost of imposing dominance at the reference point.}
Table~\ref{tab:scenario-dominance} reports individual scenario cuts on three instances. A dominance constraint~\eqref{con:binary-hssp-dominance} is active when H-SSP$_0$ and BC assign the same coefficient to $x_j$. We count a scenario comparison once if the constraint is active for one or more coordinates. On each SSLP instance shown, 100 of the 2000 selected H-PCGP cuts already dominated BC. In the other 1900 selections, imposing dominance lowered the value at $\hat{\xx}$. On GEP, a constraint was active in all 60 selections, and the value fell in 59.

\begin{table}[htbp]
\centering
\caption{Effect of imposing dominance on individual scenario cuts over 20 iterations.}\label{tab:scenario-dominance}
\small
\renewcommand{\arraystretch}{1.2}
\begin{tabular}{@{}l|cc|c@{}}
\toprule[1pt]\midrule
& \multicolumn{2}{c|}{\textbf{SSLP} $(|J|,|I|,|\Omega|)$}
& \multicolumn{1}{c}{\textbf{GEP} $(|G|,T)$} \\
\cmidrule(lr){2-3}\cmidrule(lr){4-4}
 & $(5,15,100)$ & $(10,35,100)$ & $(15,5)$ \\
\midrule
Total scenario comparisons & 2000 & 2000 & 60 \\
\midrule
At least one H-SSP$_0$ dominance constraint is active & 1900 & 1900 & 60 \\
Selected H-PCGP cut dominates BC & 100 & 100 & 1 \\
H-SSP$_0$ gives a lower cut value than H-PCGP at $\hat{\xx}$ & 1900 & 1900 & 59 \\
\midrule\bottomrule[1pt]
\end{tabular}
\end{table}

To measure the size of this loss, we return to the cuts entering the first-stage master problem. For each iteration, Figure~\ref{fig:reference-gains} reports the percentage of the H-PCGP gain over BC that is lost when we impose dominance, $100\,\frac{\ell(\hat{\xx})-\widetilde\ell(\hat{\xx})}{\ell(\hat{\xx})-\ell^0(\hat{\xx})}$. A value of zero means that the dominating cut achieves the full H-PCGP gain. Across all paired iterations, the median loss was \mbox{$0.01\%$ on SSLP and $0.40\%$ on GEP.}

\begin{figure}[!htbp]
\centering
\caption{Percentage of the H-PCGP gain over BC lost by imposing dominance at $\hat{\xx}$.}\label{fig:reference-gains}
\includegraphics[width=0.98\linewidth]{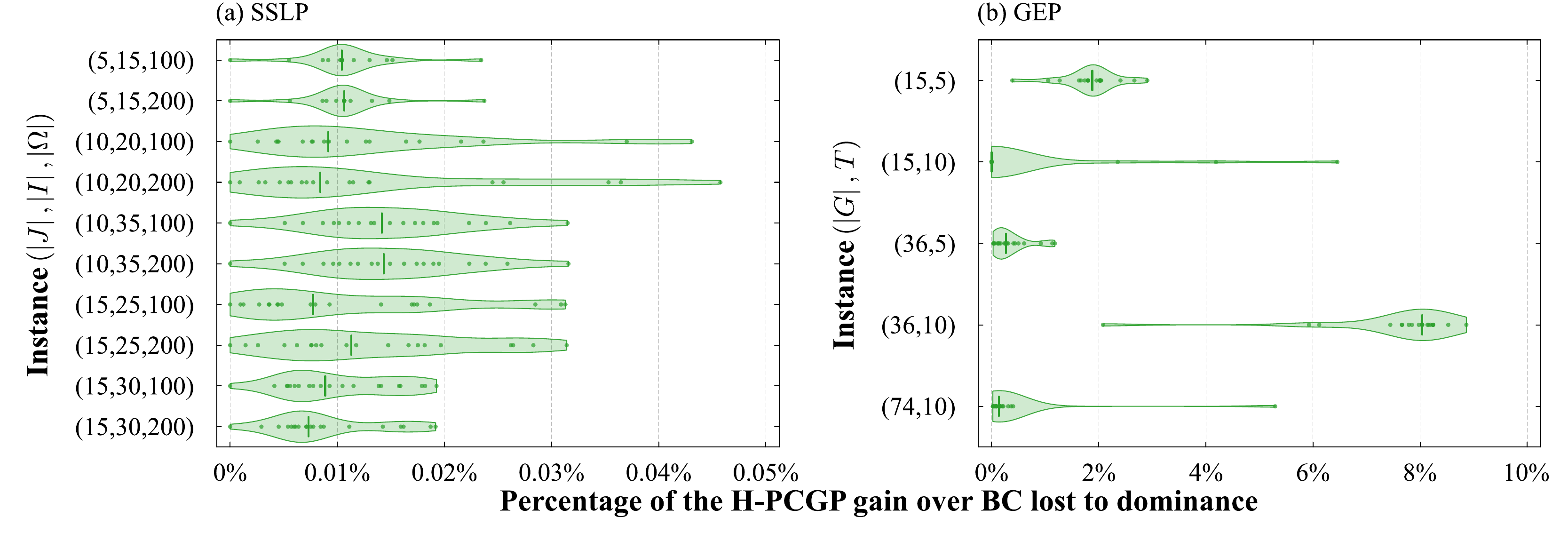}
\par\footnotesize\vspace{-2mm}
\textit{Note.} Dots mark iterations and vertical lines mark instance medians. The horizontal scales differ.
\end{figure}

On SSLP, the aggregate cut lost less than $0.05\%$ of the H-PCGP gain in every iteration, even though losses were frequent in the individual scenarios in Table~\ref{tab:scenario-dominance}. On the 36-unit GEP instances, the median loss was $0.27\%$ with five stages and $8.04\%$ with ten. H-SSP$_0$ thus achieved about $92\%$ of the H-PCGP gain at the median on the ten-stage instance.

\end{APPENDICES}
\end{document}